\documentclass[11pt,reqno]{amsart}
\usepackage[a4paper,margin=2.5cm]{geometry}
\usepackage[utf8]{inputenc}
\usepackage{amsmath,amssymb,amsfonts,amsthm}
\usepackage{mathtools}
\usepackage{enumitem}
\usepackage{tikz}
\usetikzlibrary{patterns,arrows.meta}
\usepackage{hyperref}

\allowdisplaybreaks
\newtheorem{theorem}{Theorem}[section]
\newtheorem{lemma}[theorem]{Lemma}
\newtheorem{proposition}[theorem]{Proposition}
\newtheorem{corollary}[theorem]{Corollary}
\theoremstyle{definition}
\newtheorem{definition}[theorem]{Definition}
\newtheorem{remark}[theorem]{Remark}
\numberwithin{equation}{section}

\title[]{Spectral properties of the Fourier operator with nonsymmetric thermal conductivity tensor}
\author[Francesco Mantovani]{Francesco Mantovani}
\address{(FM) Institute of Applied Mathematics, Graz University of Technology, Steyrergasse 30, 8010 Graz, Austria}
\email{francesco.mantovani@polimi.it}

\begin{document}

\begin{abstract}
The spectral theory on the $S$-spectrum investigates the spectral properties of Clifford operators.
Important examples of operators within this context are the Dirac operators on manifolds
and the vector operators forming Fourier's law of heat conduction.
In this paper we study the spectral properties of the anisotropic operator
\[T=\sum_{i=1}^n e_i \sum_{j=1}^n K_{ij}(x)\,\partial_{x_j},\]
where $\mathcal{K}(x)=(K_{ij}(x))_{i,j}$ is an invertible matrix associated with heat diffusion, which is not assumed to be symmetric. We analyze the weak formulation of the spectral problem associated with the $S$-spectrum of $T$ under Dirichlet and Robin-type boundary conditions.
We identify double sectors outside of which the weak $S$-spectral problem is uniquely solvable, and we derive estimates for the corresponding solution.
For the case where the operator $T$ has coefficients defined on $\mathbb{R}^n$, which may be regarded as a special case of Dirichlet boundary conditions, we establish a regularity result that upgrades the weak solutions to strong ones, hence these regions are contained in the $S$-resolvent set of $T$ and the estimates become $S$-resolvent estimates. We conclude that $T$ is a bisectorial operator, define the fractional powers of $T$, and finally,
we prove that the fractional powers of $T$ are vector operators for certain $\mathcal{K}$.
These operators define new classes of fractional diffusion problems for the heat equation.
\end{abstract}

\maketitle

 \medskip


\section{Introduction}\label{sec:intro}

The spectral analysis of operators on a Banach module over the Clifford
algebra $\mathbb{R}_n$ differs significantly from the complex case, due to
the noncommutativity of $\mathbb{R}_n$. Nevertheless, there is a
well established natural notion of spectrum, the so called $S$-spectrum,
together with a corresponding functional calculus, see the books
\cite{ColomboGantner2019,ColomboGantnerKimsey2018,ColomboSabadiniStruppa2011}.
For a closed right linear operator $T$ with domain $\mathrm{dom}(T)$, the
resulting spectral theory on the $S$-spectrum is based on the invertibility
of the operator
$T^2 - 2s_0 T + |s|^2$,
defined on $\mathrm{dom}(T^2)$, where $s$ is a paravector and represent the spectral parameter.
This theory originated in quaternionic quantum mechanics, since Birkhoff and von Neumann \cite{Birkhoff1936} showed that quantum mechanics can be formulated also on quaternionic Hilbert spaces, and this possibility was developed in \cite{Emch1963,Finkelstein1962,Horwitz1984} and in Adler's book \cite{Adler1995}.
For a long time, however, the appropriate notion of spectrum for quaternionic linear operators was not clear. The $S$-spectrum was introduced to provide a rigorous mathematical foundation for this theory and it was subsequently extended to Clifford operators, in the spirit of Clifford analysis
\cite{BrackxDelangheSommen1982,DiracHarm}.
Its universality property \cite{ADVCGKS} also shows that the same calculus applies to Clifford operators with no restrictions.
The $H^\infty$-functional calculus based on the $S$-spectrum was introduced in \cite{AlpayColomboQianSabadini2016Hinfinity}, intensively studied for quaternionic sectorial operators \cite{ColomboGantner2019} and
then further extended and fully developed for bisectorial fully Clifford operators in
\cite{CMS25,ADJOINT,ColomboMantovaniSchlosser2026quadratic,MantovaniSchlosser2026Projector,MantovaniSchlosserBisectorial2025}.
These works extend the classical complex theory \cite{Dunford1988,Haase,HYTONBOOK1,HYTONBOOK2,Rudin1987}
to the noncommutative setting.

\medskip
The spectral theory on the $S$-spectrum has several applications. In fractional heat diffusion, it allows one to define fractional powers of vector operators, such as the gradient, and hence fractional versions of Fourier's law \cite{ColomboDenizPinton2020,ColomboGantner2019,
ColomboMantovaniSchlosser2024Gradient,ColomboMantovaniSchlosser2026Nonlocalfourierlawsheat}.
This extends the well established classical theory of fractional powers of operators
\cite{Balakrishnan1960,G76,G78b,G78a,Kato1960,Komatsu1966,K67,K69,MartinezSanz2001,W61,Y60}.
For the Dirac operator on manifolds, the $S$-resolvent estimates on hyperbolic and spherical spaces were obtained in \cite{DIRACHYPSPHE}.

\medskip

The present work goes in the direction of fractional heat problems,
we investigate spectral properties of the first order vector operator that represents the Fourier's law
with nonsymmetric thermal conductivity tensor, which is the most general diffusion tensor and it contains as a particular case
the generalized gradient \cite{ColomboMantovaniSchlosser2024Gradient}.
We also show that the general theory of fractional powers of Clifford operators developed in \cite{ColomboMantovaniSchlosser2026Nonlocalfourierlawsheat} applies to this more general case.

\medskip
We now give some physical motivations for our studies.
Denote by $u(x,t)$ the temperature and by $\vec{q}(x,t)\in\mathbb{R}^n$ the heat flux at $x\in\mathbb{R}^n$ and time $t\geq0$. Classical heat conduction rests on two laws:
\begin{subequations}\label{Eq_two_laws}
\begin{align}
\vec{q}(x,t)+\nabla u(x,t)&=0,\qquad\text{(Fourier's law)} \label{Eq_Fouriers_law} \\
\partial_tu(x,t)+\operatorname{div}\vec{q}(x,t)&=0,\qquad\text{(conservation of energy)} \label{Eq_Conservation_of_energy}
\end{align}
\end{subequations}
see \cite[Chapter~I]{CarslawJaeger1959}. Eliminating the flux gives the heat equation
\begin{equation}\label{Eq_Heat_equation}
\partial_tu(x,t)-\Delta u(x,t)=0.
\end{equation}
Fourier's law \eqref{Eq_Fouriers_law} is local and isotropic. Crystals, composites and other types of materials
have a direction and point dependent conductivity, and in such materials Fourier's law is replaced by
\begin{equation}\label{Eq_anisotropic_Fourier}
\vec{q}(x,t)=-\mathcal{K}(x)\nabla u(x,t),\qquad\text{i.e.}\qquad q_i(x,t)=-\sum_{j=1}^nK_{ij}(x)\partial_{x_j}u(x,t),\quad i\in\{1,\dots,n\},
\end{equation}
where
$\mathcal{K}(x)=(K_{ij}(x))_{i,j=1}^n$ is the thermal conductivity tensor \cite[Chapter~XI]{Nye1957}. It has long been observed that $\mathcal{K}$ may have an antisymmetric part. Onsager's reciprocal relations \cite{Onsager1931} give $\mathcal{K}=\mathcal{K}^\intercal$ for systems which are invariant under time reversal; if this symmetry is broken, for instance by a magnetic field $B$, only the Onsager-Casimir relations
$K_{ij}(B)=K_{ji}(-B)$ remain \cite{Casimir1945,deGrootMazur1962}.
Then the antisymmetric part
$$\mathcal{K}_a:=\frac12(\mathcal{K}-\mathcal{K}^\intercal)$$
of $$\mathcal{K}=\mathcal{K}_s+\mathcal{K}_a$$ produces a heat flux perpendicular to the temperature gradient.
The tensor $\mathcal{K}_a$ does not dissipate (the second law of thermodynamics requires only $\mathcal{K}_s\geq0$ \cite{deGrootMazur1962}),
but it modifies the flux and therefore every boundary condition on the normal flux.
A model of transverse heat transport must therefore be formulated at the level of the flux.
For this reason we study the first order operator $u\mapsto\mathcal{K}\nabla u$ without assuming that $\mathcal{K}$ is symmetric.

\medskip
Nonlocal heat propagation is usually modelled by replacing $-\Delta$ in \eqref{Eq_Heat_equation} with $(-\Delta)^{\frac{\alpha}{2}}$, which leads to anomalous diffusion \cite{DiNezzaPalatucciValdinoci2012,MetzlerKlafter2000}. This, however, modifies both \eqref{Eq_Fouriers_law} and \eqref{Eq_Conservation_of_energy}.
In our approach we keep the conservation of energy, which is a fundamental law, and modify only Fourier's law.

This requires fractional powers of the vector operator in \eqref{Eq_anisotropic_Fourier}, whose components $\sum_{j=1}^n K_{ij}(x)\,\partial_{x_j}$ do not commute when $\mathcal{K}$ depends on $x$. We identify the Euclidean space $\mathbb{R}^n$ with the 1-vectors of the Clifford algebra $\mathbb{R}_n$, generated by $e_1,\dots,e_n$ with $e_i^2=-1$ and $e_ie_j=-e_je_i$ for $i\neq j$. Writing $\vec{q}=\sum_{i=1}^nq_ie_i$, the law \eqref{Eq_anisotropic_Fourier} becomes $\vec{q}=-Tu$, with
\begin{equation}\label{Eq_T}
T=\sum_{i=1}^n e_i \sum_{j=1}^n K_{ij}(x) \partial_{x_j}.
\end{equation}
We regard $T$ as an unbounded right-linear operator on the Hilbert module $L^2(\Omega)$ of $\mathbb{R}_n$-valued functions. The nonlocal Fourier's law we consider is
\begin{equation}\label{Eq_nonlocal_Fourier}
\vec{q}(x,t)=-p_\alpha(T)u(x,t),\qquad \partial_tu(x,t)+\operatorname{div}\vec{q}(x,t)=0,
\end{equation}
which reduces to \eqref{Eq_anisotropic_Fourier} and \eqref{Eq_Conservation_of_energy} for $\alpha=1$. This law makes sense only if $p_\alpha(T)u$ is a vector field for real valued $u$.

In \cite{ColomboMantovaniSchlosser2024Gradient} we studied the $S$-spectral problem for the diagonal case $\mathcal{K}=\operatorname{diag}(a_1,\dots,a_n)$. We proved that this operator is bisectorial (Definition~\ref{defi_Bisectorial_operator}), with $S$-spectrum (Definition~\ref{defi_S_spectrum}) on both the positive and the negative real axis. Since intrinsic functions are real on the real axis, the branch cut of $s^\alpha$ cannot be rotated as in the complex case. Following \cite{ColomboMantovaniSchlosser2026Nonlocalfourierlawsheat,MantovaniSchlosserBisectorial2025}, we use the functions
\begin{equation}\label{Eq_palpha_qalpha}
p_\alpha(s):=\begin{cases} s^\alpha, & \operatorname{Sc}(s)>0, \\ -(-s)^\alpha, & \operatorname{Sc}(s)<0, \end{cases}\qquad q_\alpha(s):=\begin{cases} s^\alpha, & \operatorname{Sc}(s)>0, \\ (-s)^\alpha, & \operatorname{Sc}(s)<0, \end{cases}
\end{equation}
where
\begin{equation}\label{Eq_salpha}
s^\alpha:=|s|^\alpha e^{J\alpha\arg(s)},\qquad\operatorname{Sc}(s)>0,
\end{equation}
with $J\in\mathbb{S}$ such that $s\in\mathbb{C}_J$ and $\arg(s)\in(-\frac{\pi}{2},\frac{\pi}{2})$. The $H^\infty$-functional calculus \cite[Definition~5.3]{MantovaniSchlosserBisectorial2025} defines $p_\alpha(T)$ and $q_\alpha(T)$ for every bisectorial operator $T$ if $\alpha>0$, and for every $\alpha\in\mathbb{R}$ if $T$ is moreover injective, see \cite[Definitions~3.1 and 3.12]{ColomboMantovaniSchlosser2026Nonlocalfourierlawsheat}; the quadratic estimates \cite{ColomboMantovaniSchlosser2026quadratic} and the spectral projectors \cite{MantovaniSchlosser2026Projector} give the boundedness of the $H^\infty$-functional calculus.
We show that \eqref{Eq_T} with a general, not necessarily symmetric, tensor $\mathcal{K}$ fits into this framework.

\medskip
{\em Assumptions.}
Throughout the paper $n\geq3$ and $\Omega\subseteq\mathbb{R}^n$ is a minimally smooth domain in the sense of \cite[Chapter~VI, Section~3.3]{Stein1970SingularIntegrals}. We assume $K_{ij}\in C^1(\overline{\Omega})$ for all $i,j$, with no symmetry assumption on $\mathcal{K}$. We further require
\begin{equation}\label{eq:Kij is L-infinity}
K_{ij} \in L^\infty (\Omega),\quad i,j\in\{1,\dots,n\},\qquad\text{and set}\qquad M_{\mathcal{K}}:=\sum_{i=1}^n\Big(\sum_{m=1}^n\|K_{im}\|_{\infty}^2\Big)^{1/2},
\end{equation}
\begin{equation}\label{eq:m_K constant}
m_{\mathcal{K}}:= \inf_{x \in \Omega} \min \sigma(\mathcal{K}^\intercal(x)\mathcal{K}(x))>0,
\end{equation}
so that $\mathcal{K}(x)$ is uniformly invertible. Note that $\mathcal{K}_s$ need not be positive definite, for example, $\mathcal{K}$ may be a rotation. Finally, we assume
\begin{equation}\label{eq:partial derivatives Kij are L^n}
\sum_{l=1}^n K_{jl} \partial_{x_l}K_{im} \in L^n(\Omega),\quad i,j,m\in\{1,\dots,n\},\ i\neq j,
\end{equation}
\begin{equation}\label{eq:partial derivatives Kij are L^n 2}
\sum_{l=1}^n K_{im}\partial_{x_l}K_{il} \in L^n(\Omega),\quad i,m\in\{1,\dots,n\},
\end{equation}
and define the finite constant
\begin{equation}\label{eq:M_K' constant}
M_{\mathcal{K}}':=\sum_{i=1}^n\bigg( \sum_{m=1}^n \bigg\| \sum_{\substack{j=1\\j \ne i}}^n \Big( \sum_{l=1}^n K_{jl} \partial_{x_l}K_{im} \Big)^2 + \Big(\sum_{l=1}^n K_{im}\partial_{x_l}K_{il} \Big)^2\bigg\|_{L^\frac{n}{2}} \bigg)^{\frac{1}{2}}.
\end{equation}
Thus $M_\mathcal{K}$ measures the size of $\mathcal{K}$, $m_\mathcal{K}$ its invertibility and $M'_\mathcal{K}$ its spatial variation. Our main smallness condition is $m_\mathcal{K}>C_SM'_\mathcal{K}$, where $C_S$ is the Sobolev constant of \cite[Lemma~\ref{lem_Sobolev_inequality}]{Talenti1976BestConstSobolev}.

\medskip
{\em Main results and structure of the paper.}
Section~\ref{sec_Preliminaries} collects the preliminaries on Clifford modules, the $S$-spectrum and bisectorial operators. In Section~\ref{sec:weak} we compute $T^2$ observing that the mixed second order terms cancel for every $\mathcal{K}$, and $T^2$ has principal part $-\sum_{l,m}(\mathcal{K}^\intercal\mathcal{K})_{lm}\partial_{x_l}\partial_{x_m}$.
Here the nonsymmetric structure becomes visible since
$$\mathcal{K}^\intercal\mathcal{K}=\mathcal{K}_s^2-\mathcal{K}_a^2+[\mathcal{K}_s,\mathcal{K}_a]$$
depends on $\mathcal{K}_a.
$
We then derive the sesquilinear form associated with the operator
$$Q_s[T]=T^2-2s_0T+|s|^2$$
and with the related boundary conditions.
The analysis relies on Sobolev spaces and elliptic theory \cite{AdamsFournier2003,GilbargTrudinger2001Elliptic,Grisvard1985}.

In Section~\ref{sec:dirichlet} we treat Dirichlet boundary conditions. Theorem~\ref{thm:bisectoriality estimates} shows that
$$Q_s[T]u=f$$ is uniquely weakly solvable in $H^1_0(\Omega)$ for all $s$ outside the double sector $|s|\leq\alpha_\mathcal{K}|s_0|$, with explicit estimates of the solution. On domains of finite width or of finite measure, Proposition~\ref{prop:strip} and Corollary~\ref{cor:strip} show that the solvability region also contains a neighbourhood of the origin: the set of $s$ for which unique weak solvability may fail is confined to two closed balls centred on the real axis and to the part of the double sector lying outside a ball centred at the origin, in particular the region contains a vertical strip around the imaginary axis.

In Section~\ref{sec:robin} we treat Robin-type boundary conditions. Theorem~\ref{thm:weak resolvent robin case} gives an analogous result, in general with a gap around the origin. This gap disappears for constant $\mathcal{K}$ and a non-negative Robin coefficient (Corollary~\ref{cor:robin constant}).

In Section~\ref{sec:Rn} we take $\Omega=\mathbb{R}^n$ and assume that the first derivatives of $\mathcal{K}$ are bounded. Theorem~\ref{thm:regularity} turns weak solutions into strong ones, Corollary~\ref{cor:domain T2} gives $\operatorname{dom}(T^2)=H^2(\mathbb{R}^n)$, and Lemma~\ref{lem:T closed} shows that $T$ is closed. Our main result, Theorem~\ref{thm:T is bisectorial}, proves that $T$ is injective and bisectorial of angle
\[
\omega_\mathcal{K}=\arctan\sqrt{\alpha_\mathcal{K}^2-1}.
\]
Since $T^2$ is $m$-accretive, $T$ has a bounded $H^\infty$-functional calculus (Proposition~\ref{prop:T2 m accretive}) and $\operatorname{dom}(p_\alpha(T))=\operatorname{dom}(q_\alpha(T))$ (Corollary~\ref{cor:domains}).
Finally, for constant $\mathcal{K}$, Theorem~\ref{thm:fractional powers are vector} shows that $p_\alpha(T)u$ is vector valued for real valued $u$. Hence the nonlocal Fourier law \eqref{Eq_nonlocal_Fourier} is well posed.

\section{Preliminaries on Clifford algebras and Clifford modules}\label{sec_Preliminaries}

The underlying algebra in this article is the real \textit{Clifford algebra} $\mathbb{R}_n$ over $n$ \textit{imaginary units} $e_1,\dots,e_n$, which satisfy the relations
\begin{equation*}
e_i^2=-1\qquad\text{and}\qquad e_ie_j=-e_je_i,\qquad i\neq j\in\{1,\dots,n\}.
\end{equation*}

Every $s\in\mathbb{R}_n$ can be written as
\[s=\sum_{A\in\mathcal{A}}s_Ae_A,\quad \text{with }s_A\in\mathbb{R},\]
where $\mathcal{A}$ is the set of all ordered multi-indices $A=(i_1,\dots,i_k)$ with $1\leq i_1<\dots<i_k\leq n$, $0\leq k\leq n$, and $e_A:=e_{i_1}\cdots e_{i_k}$, $e_\emptyset:=1$.
We define the scalar part and the norm of a Clifford number $s \in \mathbb{R}_n$, respectively, by
\begin{equation*}
    \operatorname{Sc}(s):=s_\emptyset\quad \text{and}\quad |s|:=\left(\sum_{A\in\mathcal{A}}s_A^2\right)^{1/2},
\end{equation*}
and the Clifford conjugation is the real-linear map defined by \[\overline{e_A}:=(-1)^{\frac{k(k+1)}{2}}e_A,\quad\text{for }|A|=k.\]
In particular $\overline{e_i}=-e_i$ for $i \in \{1,\dots,n\}$, $\overline{\lambda}=\lambda$ for $\lambda\in\mathbb{R}$ and it holds $\overline{sp}=\overline{p}\,\overline{s}$, for $s,p \in \mathbb{R}_n$.

We denote by
\begin{enumerate}
\item[] $\mathbb{R}^{n+1}:=\big\{x_0+x_1e_1+\dots+x_ne_n\;\big|\;x_0,x_1,\dots,x_n\in\mathbb{R}\big\}$ the subset of all \textit{paravectors}, \medskip
\item[] $\mathbb{R}^{n}:=\big\{x_1e_1+\dots+x_ne_n\;\big|\;x_1,\dots,x_n\in\mathbb{R}\big\}$ the subset of all \textit{1-vectors} in $\mathbb{R}_n$, \medskip
\item[] $\mathbb{S}:=\big\{x_1e_1+\dots+x_ne_n\;\big|\;x_1^2+\dots+x_n^2=1\big\}$ the set of all \textit{imaginary units}, \medskip
\item[] $\mathbb{C}_J:=\big\{x+Jy\;\big|\;x,y\in\mathbb{R}\}$ the \textit{complex plane} of the imaginary unit $J\in\mathbb{S}$. \medskip
\end{enumerate}
One can easily verify that $J^2=-1$ for every $J \in \mathbb{S}$, and this observation provides a motivation for the terminology adopted for $\mathbb{S}$ and for the associated complex plane $\mathbb{C}_J$.
Note that every paravector $s \in \mathbb{R}^{n+1}$ can be written as $s = s_0 + \vec{s}$, where $s_0 = \operatorname{Sc}(s) \in \mathbb{R}$ and $\vec{s} \in \mathbb{R}^n$. In particular
\begin{equation*}
    s=s_0 + \vec{s} = s_0 + \frac{\vec{s}}{|\vec{s}|}|\vec{s}|=s_0 + J_s|\vec{s}|, \quad \text{with }J_s:=\frac{\vec{s}}{|\vec{s}|} \in \mathbb{S},
\end{equation*}
hence $s$ can be written as a complex number in the complex plane $\mathbb{C}_{J_s}$.
The computations of this paper rely on the following well known facts  in Lemma \ref{lem:Clifford norms}.
 For the sake of completness  we add a short proof.

\begin{lemma}\label{lem:Clifford norms}
Let $s,p\in\mathbb{R}_n$. Then:
\begin{enumerate}[label*=\emph{(\roman*)}]
\item $|\overline{s}|=|s|$, $\operatorname{Sc}(\overline{s}p)=\sum_{A\in\mathcal{A}}s_Ap_A$ and $\operatorname{Sc}(sp)=\operatorname{Sc}(ps)$; in particular $|s| = \operatorname{Sc}(s\overline{s})$.
\item if $s$ or $p$ is a paravector, then $|sp|=|s|\,|p|$; in particular $|e_is|=|s|$ for every $i\in\{1,\dots,n\}$;
\item $|sp|\leq 2^{\frac{n}{2}}|s|\,|p|$.
\end{enumerate}
\end{lemma}

\begin{proof}
(i) The first identity is clear, since $\overline{e_A}=\pm e_A$. For $A,B\in\mathcal{A}$ one has $e_Ae_B=\pm e_{A\triangle B}$, where $A\triangle B$ is the symmetric difference; hence $\operatorname{Sc}(e_Ae_B)\neq0$ only if $A=B$, and in this case
\[e_A^2=(-1)^{\frac{|A|(|A|-1)}{2}}(-1)^{|A|}=(-1)^{\frac{|A|(|A|+1)}{2}},\]
so that $\overline{e_A}e_A=1$. This gives $\operatorname{Sc}(\overline{a}b)=\sum_Aa_Ab_A$, and also $\operatorname{Sc}(ab)=\sum_Aa_Ab_A\operatorname{Sc}(e_A^2)=\operatorname{Sc}(ba)$.

(ii) If $s=s_0+\vec{s}$ is a paravector, then $\overline{s}s=s\overline{s}=s_0^2-\vec{s}^2=|s|^2$. By (i),
\[|sp|^2=\operatorname{Sc}(\overline{p}\,\overline{s}sp)=|s|^2\operatorname{Sc}(\overline{p}p)=|s|^2|p|^2.\]
If $p$ is a paravector, again by (i)
\[|sp|^2=\operatorname{Sc}(\overline{p}\,\overline{s}sp)=\operatorname{Sc}(sp\overline{p}\,\overline{s})=|p|^2\operatorname{Sc}(s\overline{s})=|p|^2|s|^2.\]

(iii) Since the map $B\mapsto A\triangle B$ is a bijection of $\mathcal{A}$, we have $|e_Ap|=|p|$ for every $A\in\mathcal{A}$. Hence, by the Cauchy--Schwarz inequality in $\mathbb{R}^{2^n}$,
\[|sp|\leq\sum_A|s_A|\,|e_Ap|=|p|\sum_A|s_A|\leq 2^{\frac{n}{2}}|s|\,|p|.\qedhere\]
\end{proof}

We consider \textit{Banach modules} over $\mathbb{R}_n$, which are real Banach spaces $V$
where the linearity of the space is compatible with $\mathbb{R}_n$. The space of bounded, everywhere defined right-linear operators $T:V\rightarrow V$ is denoted by $\mathcal{B}(V)$ and the set of closed right-linear operators by $\mathcal{K}(V)$. For the notation and the objects related to the Clifford algebra $\mathbb{R}_n$ we refer to \cite[Section~2]{MantovaniSchlosserBisectorial2025}. \medskip

Different from complex Banach spaces, in Banach modules over $\mathbb{R}_n$ the spectrum of a right-linear operator $T$ is connected to the bounded invertibility of the operator
\begin{equation}\label{Eq_Qs}
Q_s[T]:=T^2-2s_0T+|s|^2,\qquad\text{with }\operatorname{dom}(Q_s[T]):=\operatorname{dom}(T^2).
\end{equation}
See \cite[Section~3.1]{ColomboGantnerKimsey2018} for an explanation of the necessity of this quadratic operator.

\begin{definition}[$S$-Spectrum]\label{defi_S_spectrum}
For every $T\in\mathcal{K}(V)$, its \textit{$S$-resolvent set} and \textit{$S$-spectrum} are defined as
\begin{equation*}
\rho_S(T):=\big\{s\in\mathbb{R}^{n+1}\;\big|\;Q_s[T]^{-1}\in\mathcal{B}(V)\big\},\qquad\text{and}\qquad\sigma_S(T):=\mathbb{R}^{n+1}\setminus\rho_S(T).
\end{equation*}
Moreover, for every $s\in\rho_S(T)$ we define the \textit{left} and the \textit{right $S$-resolvent operators}
\begin{equation}\label{Eq_SL_SR}
S_L^{-1}(s,T):=Q_s[T]^{-1}\overline{s}-TQ_s[T]^{-1},\qquad\text{and}\qquad S_R^{-1}(s,T):=(\overline{s}-T)Q_s[T]^{-1}.
\end{equation}
\end{definition}

Here, for a right-linear operator $B$ and $c\in\mathbb{R}_n$, the operators $cB$ and $Bc$ are defined by $(cB)v:=c(Bv)$ and $(Bc)v:=B(cv)$, see \cite[(2.9a), (2.9b)]{MantovaniSchlosserBisectorial2025}; this is the meaning of $Q_s[T]^{-1}\overline{s}$ in \eqref{Eq_SL_SR}.

For every $\omega\in(0,\frac{\pi}{2})$ we define the open \textit{double sector}
\begin{equation*}
D_\omega:=\big\{re^{J\phi}\;\big|\;r>0,\,J\in\mathbb{S},\,\phi\in(-\omega,\omega)\cup(\pi-\omega,\pi+\omega)\big\}.
\end{equation*}

\begin{definition}[Bisectorial operator]\label{defi_Bisectorial_operator}
An operator $T\in\mathcal{K}(V)$ is called \textit{bisectorial of angle} $\omega\in(0,\frac{\pi}{2})$, if its $S$-spectrum is contained in the closed double sector
\begin{equation}\label{Eq_Bisectorial_Spectrum}
\sigma_S(T)\subseteq\overline{D_\omega},
\end{equation}
and for every $\varphi\in(\omega,\frac{\pi}{2})$ there exists some $C_\varphi\geq 0$, such that the left $S$-resolvent \eqref{Eq_SL_SR} satisfies
\begin{equation}\label{Eq_SL_estimate}
\Vert S_L^{-1}(s,T)\Vert\leq\frac{C_\varphi}{|s|},\qquad s\in\mathbb{R}^{n+1}\setminus(D_\varphi\cup\{0\}).
\end{equation}
\end{definition}

The $H^{\infty}$-functional calculus for unbounded bisectorial operators in Clifford modules was established in \cite{MantovaniSchlosserBisectorial2025}, following \cite{AlpayColomboQianSabadini2016Hinfinity,ColomboGantner2019}.
It is possible to define $f(T)$ via the $\omega$-functional calculus \cite[Definition~3.5]{MantovaniSchlosserBisectorial2025} if $f$ is holomorphic and decays at zero and at infinity, and via the $H^\infty$-functional calculus \cite[Definition~5.3]{MantovaniSchlosserBisectorial2025} if $f$ is holomorphic and polynomially growing at zero and infinity.

\medskip
Throughout this paper, $\underline{u}$ denotes a column vector with Clifford-valued components $u_1,\dots,u_n$, and $\mathcal{A}$ denotes a matrix with Clifford-valued components $(\mathcal{A})_{ij}$, $1 \le i,j \le n$; matrix products and matrix-vector products are the usual ones, i.e.
$$(\mathcal{AB})_{ij} = \sum_{k=1}^n (\mathcal{A})_{ik} (\mathcal{B})_{kj}$$ and $$(\mathcal{A}\underline{u})_i = \sum_{j=1}^n (\mathcal{A})_{ij} u_j.$$
We denote by $\mathcal{K}:\Omega \to M_n(\mathbb{R})$ the matrix-valued function with real entries $(\mathcal{K})_{ij}=K_{ij}$.

\medskip
For $p \in [1,+\infty]$, we denote by $L^p(\Omega)$ the Banach space of (equivalence classes of) Clifford-valued functions $u:\Omega \to \mathbb{R}_n$ such that $|u|\in L^p(\Omega)$, with norm $\|u\|_{L^p}:=\||u|\|_{L^p}$. For $u \in L^p(\Omega)$ and $s \in \mathbb{R}_n$, the functions $(us)(x):=u(x)s$ and $(su)(x)=su(x)$ belong to $L^p(\Omega)$, so that the $L^p$-spaces are two-sided Banach modules over $\mathbb{R}_n$.
The space $L^2(\Omega)$ is endowed with the Clifford-valued inner product
\begin{equation*}
\langle u,v\rangle_{L^2}:= \int_\Omega \overline{u(x)}\,v(x)\,dx,\quad\text{whose scalar part is}\quad \operatorname{Sc} \langle u,v\rangle_{L^2}= \sum_{A \in \mathcal{A}} \int_\Omega u_A(x)\, v_A(x)\,dx
\end{equation*}
by Lemma~\ref{lem:Clifford norms}(i). Hence $\|u\|_{L^2}^2=\operatorname{Sc} \langle u,u\rangle_{L^2}$ and $L^2(\Omega)$ is a Hilbert module whose Hilbert space structure is given by the real inner product $\operatorname{Sc}\langle\cdot,\cdot\rangle_{L^2}$. By Lemma~\ref{lem:Clifford norms}, for every $u,v\in L^2(\Omega)$ and every $c\in\mathbb{R}_n$ (see also \cite[Lemma~2.1]{ColomboMantovaniSchlosser2024Gradient}),
\begin{equation}\label{eq:Clifford Cauchy Schwarz}
|\langle u,v\rangle_{L^2}|\leq 2^{\frac{n}{2}}\|u\|_{L^2}\|v\|_{L^2},\qquad |\operatorname{Sc}\langle u,v\rangle_{L^2}|\leq\|u\|_{L^2}\|v\|_{L^2},\qquad \langle cu,v\rangle_{L^2}=\langle u,\overline{c}v\rangle_{L^2}.
\end{equation}
Moreover $\operatorname{Sc}\langle u,v\rangle_{L^2}=\operatorname{Sc}\langle v,u\rangle_{L^2}$, since $\operatorname{Sc}(\overline{a})=\operatorname{Sc}(a)$.

\medskip

The Sobolev spaces $H^k(\Omega)$ of Clifford-valued functions are defined componentwise. In particular, the space $H^1(\Omega)$ is a Hilbert module with the Clifford inner product
\begin{equation*}
\langle u,v\rangle_{H^1} = \langle u,v\rangle_{L^2} + \sum_{i=1}^n \langle \partial_{x_i}u, \partial_{x_i} v\rangle_{L^2},
\end{equation*}
whose scalar part is the real inner product of $H^1(\Omega)$. We set
\begin{equation*}
\|u\|_D:= \Big( \sum_{i=1}^n \left\|\partial_{x_i}u\right\|_{L^2}^2\Big)^{\frac{1}{2}},\qquad\text{so that}\qquad \|u\|_{H^1}^2=\|u\|_{L^2}^2+\|u\|_D^2.
\end{equation*}
Finally, we introduce the $L^2$-space of column-vector Clifford valued functions
\begin{equation*}
\mathcal{L}^2(\Omega):= \left\{ \underline{u}= (u_1,\dots,u_n)^\intercal\,:\, u_i \in L^2(\Omega)\text{ for every }i \in \{1,\dots,n\}\right\},
\end{equation*}
equipped with the Clifford inner product
$$\langle \underline{u},\underline{v}\rangle_{\mathcal{L}^2}:= \sum_{i=1}^n \langle u_i,v_i\rangle_{L^2}$$ and the norm
$$\|\underline{u}\|_{\mathcal{L}^2}:= \sqrt{\operatorname{Sc}\langle\underline{u},\underline{u}\rangle_{\mathcal{L}^2}}= \sqrt{\sum_{i=1}^n\|u_i\|^2_{L^2}}.
$$
The inequalities \eqref{eq:Clifford Cauchy Schwarz} also hold in $\mathcal{L}^2(\Omega)$. In particular, if $u \in H^1(\Omega)$ then its gradient is $\underline{\nabla}u:=(\partial_{x_1} u,\dots,\partial_{x_n} u)^\intercal\in \mathcal{L}^2(\Omega)$, and $\|u\|_D = \|\underline{\nabla}u\|_{\mathcal{L}^2}$.

\section{Weak formulation}\label{sec:weak}

The $S$-spectral problem consists in determining the paravectors $s=s_0+\vec{s}$ for which the operator $Q_s[T]=T^2-2s_0T+|s|^2$ fails to have a bounded inverse. Set
\begin{equation*}
(\mathcal{K}\underline{\nabla})_i:= \sum_{j=1}^n K_{ij} \partial_{x_j},\qquad\text{so that}\qquad T = \sum_{i=1}^n e_i (\mathcal{K}\underline{\nabla})_i.
\end{equation*}
Since the coefficients $K_{ij}$ are real valued, the real scalar operators $(\mathcal{K}\underline{\nabla})_i$ commute with the left multiplication by the constant imaginary units $e_j$. Using $e_i^2=-1$ and $e_ie_j=-e_je_i$ for $i\neq j$, we find, for $u\in H^2(\Omega)$,
\begin{align}
\notag
T^2 &= \sum_{i,j=1}^n e_i e_j (\mathcal{K}\underline{\nabla})_i (\mathcal{K}\underline{\nabla})_j\\ \label{eq:T^2 eq1}
&=- \sum_{i=1}^n (\mathcal{K}\underline{\nabla})_i(\mathcal{K}\underline{\nabla})_i + \sum_{i<j} e_i e_j [(\mathcal{K}\underline{\nabla})_i(\mathcal{K}\underline{\nabla})_j-(\mathcal{K}\underline{\nabla})_j(\mathcal{K}\underline{\nabla})_i].
\end{align}
By the Leibniz rule,
\begin{equation*}
(\mathcal{K}\underline{\nabla})_i(\mathcal{K}\underline{\nabla})_j =\sum_{l,m=1}^n K_{il} \partial_{x_l} \left( K_{jm} \partial_{x_m}\right)=\sum_{l,m=1}^n \Big(K_{il}K_{jm}\partial_{x_l}\partial_{x_m}+K_{il}(\partial_{x_l}K_{jm})\partial_{x_m}\Big),
\end{equation*}
so that the second term in \eqref{eq:T^2 eq1} equals
\begin{align}
\sum_{i<j} e_ie_j \sum_{l,m=1}^n\Big[ \left(K_{il}K_{jm}-K_{jl}K_{im} \right) \partial_{x_l}\partial_{x_m}
+\left(K_{il}\partial_{x_l}K_{jm}-K_{jl}\partial_{x_l}K_{im}\right)\partial_{x_m} \Big]. \label{eq:T^2 eq2}
\end{align}
For each $i<j$, the coefficient
$$c_{l,m}^{(i,j)}:=K_{il}K_{jm}-K_{jl}K_{im}$$ is antisymmetric in $(l,m)$, while
$$\partial_{x_l}\partial_{x_m}=\partial_{x_m}\partial_{x_l}\ \ \ {\rm on}\ \ \  H^2(\Omega).$$
 Therefore
\begin{equation}\label{eq:T^2 eq3}
\sum_{l,m=1}^n \left( K_{il}K_{jm}-K_{jl}K_{im} \right) \partial_{x_l}\partial_{x_m} = 0.
\end{equation}
This cancellation is the key structural property of $T$: for every, not necessarily symmetric, tensor $\mathcal{K}$, no second order derivatives with bivector coefficients survive in $T^2$.
Setting
\[
B_{ij}:=\sum_{l,m=1}^nK_{jl}(\partial_{x_l}K_{im})\partial_{x_m},
\]
the first order part of \eqref{eq:T^2 eq2} is $\sum_{i<j}e_ie_j(B_{ji}-B_{ij})$, and since $e_ie_j=-e_je_i$ for $i\neq j$,
\[
-\sum_{\substack{i,j=1\\i \ne j}}^n e_ie_jB_{ij}=-\sum_{i<j}e_ie_jB_{ij}-\sum_{i>j}e_ie_jB_{ij}=-\sum_{i<j}e_ie_jB_{ij}+\sum_{i<j}e_ie_jB_{ji}.
\]
Hence
\begin{align}\notag
T^2 &=- \sum_{i=1}^n \sum_{l,m=1}^n K_{il}\partial_{x_l}\left(K_{im}\partial_{x_m}\right)-\sum_{\substack{i,j=1\\i \ne j}}^n e_ie_j \sum_{l,m=1}^n K_{jl}(\partial_{x_l}K_{im})\partial_{x_m}\\ \label{eq:T^2 eq4}
&= - \sum_{i=1}^n \sum_{l,m=1}^n K_{il}\partial_{x_l}\left(K_{im}\partial_{x_m}\right) - \sum_{i=1}^n e_i \sum_{m=1}^n X_{im}\partial_{x_m},
\end{align}
where
\begin{equation}
\label{eq:X_im notation}
X_{im}:= \sum_{\substack{j=1\\j \ne i}}^n e_j \sum_{l=1}^n K_{jl} \partial_{x_l}K_{im}
\end{equation}
is 1-vector valued.
Formula \eqref{eq:T^2 eq4} shows that $T^2$ is the sum of a scalar second order operator, whose principal part is $-\sum_{l,m=1}^n(\mathcal{K}^\intercal\mathcal{K})_{lm}\partial_{x_l}\partial_{x_m}$, and of the first order operator $-\sum_{i,m=1}^ne_iX_{im}\partial_{x_m}$, which vanishes when $\mathcal{K}$ is constant. Note that, although $X_{im}$ is a 1-vector, its coefficients
$$
e_iX_{im}=\sum_{j\neq i}e_ie_j\sum_{l=1}^nK_{jl}\partial_{x_l}K_{im}$$
are bivector valued, since only the indices $j\neq i$ occur. Since $\mathcal{K}^\intercal\mathcal{K}$ is symmetric and, by \eqref{eq:m_K constant}, uniformly positive definite, the principal part of $T^2$ is uniformly elliptic even though $\mathcal{K}$ itself is not symmetric.

\medskip

To derive the weak formulation, let $u \in H^2(\Omega)$ and $v\in H^1(\Omega)$; in order to have $T^2u\in L^2(\Omega)$ we assume here, in addition, that the first derivatives of $K_{ij}$ are bounded, and that $\Omega$ is a Lipschitz domain, so that the Gauss-Green formula
\[
\int_\Omega\overline{\partial_{x_l}w}\,\phi\,dx=-\int_\Omega\overline{w}\,\partial_{x_l}\phi\,dx+\int_{\partial\Omega}\nu_l\,\overline{w}\,\phi\,d\sigma,\qquad w,\phi\in H^1(\Omega),
\]
holds componentwise, since \cite[Theorem~1.5.3.1]{Grisvard1985}, for real valued functions on a bounded Lipschitz domain, can be applied for Clifford valued functions to each product $w_A\phi_B$, since
\[
\overline{w}\phi=\sum_{A,B}w_A\phi_B\overline{e_A}e_B.
\]
In the three situations in which this formula is used below the boundary term is either explicitly handled or absent: in Section~\ref{sec:robin} the domain is bounded and Lipschitz; in Section~\ref{sec:dirichlet} the test functions belong to $H^1_0(\Omega)$, and for $\phi\in H^1_0(\Omega)$ the formula without boundary term holds on every open set $\Omega$, by the definition of weak derivatives and the density of $C_c^\infty(\Omega)$ in $H^1_0(\Omega)$; in Section~\ref{sec:Rn} we have $\Omega=\mathbb{R}^n$ and the computation is first done for $\phi\in C_c^\infty(\mathbb{R}^n)$. Here $\underline{\nu} = (\nu_1,\dots, \nu_n)$ is the outer unit normal vector of $\partial \Omega$. We have
\begin{align*}
\langle T^2u,v\rangle_{L^2} &= - \sum_{i=1}^n \sum_{l,m=1}^n\left\langle K_{il}\partial_{x_l}\left(K_{im}\partial_{x_m}u\right),v\right\rangle_{L^2}- \sum_{i=1}^n \sum_{m=1}^n\left\langle e_i X_{im}\partial_{x_m}u,v\right\rangle_{L^2}\\
&= - \sum_{i=1}^n \sum_{l,m=1}^n\left\langle \partial_{x_l}\left(K_{im}\partial_{x_m}u\right),K_{il} v\right\rangle_{L^2}- \sum_{i=1}^n \sum_{m=1}^n \left\langle \partial_{x_m}u,X_{im}e_iv\right\rangle_{L^2}\\
&= \sum_{i=1}^n \sum_{l,m=1}^n\left\langle K_{im}\partial_{x_m}u,\partial_{x_l}(K_{il} v)\right\rangle_{L^2} - \sum_{i=1}^n \sum_{l,m=1}^n\left\langle \nu_l K_{im}\partial_{x_m}u,K_{il} v\right\rangle_{L^2(\partial\Omega)} \\
&\quad- \sum_{i=1}^n \sum_{m=1}^n \left\langle \partial_{x_m}u,X_{im}e_iv\right\rangle_{L^2}\\
&= \sum_{i=1}^n \left\langle \sum_{m=1}^n K_{im}\partial_{x_m}u,\sum_{l=1}^n K_{il}\partial_{x_l}v\right\rangle_{L^2}+\sum_{i=1}^n \sum_{m=1}^n\left\langle K_{im}\partial_{x_m}u,\sum_{l=1}^n (\partial_{x_l}K_{il})v\right\rangle_{L^2}\\
&\quad- \sum_{i=1}^n \sum_{l,m=1}^n\left\langle \nu_l K_{im}\partial_{x_m}u,K_{il} v\right\rangle_{L^2(\partial\Omega)}- \sum_{i=1}^n \sum_{m=1}^n \left\langle \partial_{x_m}u,X_{im}e_iv\right\rangle_{L^2}\\
&= \sum_{i=1}^n \left\langle \sum_{m=1}^n K_{im}\partial_{x_m}u,\sum_{l=1}^n K_{il}\partial_{x_l}v\right\rangle_{L^2}- \sum_{i=1}^n \sum_{m=1}^n \left\langle \partial_{x_m}u,Z_{im}e_iv\right\rangle_{L^2}\\
&\quad- \sum_{i=1}^n \sum_{l,m=1}^n\left\langle \nu_l K_{im}\partial_{x_m}u,K_{il} v\right\rangle_{L^2(\partial\Omega)},
\end{align*}
where
\begin{equation}
\label{eq:Yim and Zim notation}
Y_{im}:= e_i\sum_{l=1}^nK_{im}\partial_{x_l}K_{il}\quad\text{and}\quad Z_{im}:= X_{im}+Y_{im}.
\end{equation}

Note that in the second equality we used \eqref{eq:Clifford Cauchy Schwarz}, together with
\[\overline{e_iX_{im}}=\overline{X_{im}}\,\overline{e_i}=(-X_{im})(-e_i)=X_{im}e_i,\]
which holds because $X_{im}$ is 1-vector valued, in the third equality we used the Gauss-Green formula and, finally, in the last equality we used that
\[
\Big\langle w,\Big(K_{im}\sum_{l=1}^n\partial_{x_l}K_{il}\Big)v\Big\rangle_{L^2}=-\Big\langle w,e_i\Big(K_{im}\sum_{l=1}^n\partial_{x_l}K_{il}\Big)e_iv\Big\rangle_{L^2},
\]
which holds since $K_{im}$ and $\partial_{x_l}K_{il}$ are real and $e_i^2=-1$.

Like $X_{im}$, the function $Y_{im}$ is 1-vector valued, so that $Z_{im}$ is also 1-vector valued, depends only on $\mathcal{K}$ and its first derivatives, and vanishes when $\mathcal{K}$ is constant. Since $X_{im}$ has components only along $e_j$, $j\neq i$, and $Y_{im}$ only along $e_i$, it holds
\begin{equation}\label{eq:modulus Zim}
|Z_{im}|^2=\sum_{\substack{j=1\\j \ne i}}^n \Big( \sum_{l=1}^n K_{jl} \partial_{x_l}K_{im} \Big)^2 + \Big(\sum_{l=1}^n K_{im}\partial_{x_l}K_{il} \Big)^2,
\end{equation}
which is the function appearing in \eqref{eq:M_K' constant}.
Since the $K_{ij}$ are real,
$$\sum_i\langle(\mathcal{K}\underline{\nabla}u)_i,(\mathcal{K}\underline{\nabla}v)_i\rangle_{L^2}=\langle \mathcal{K}\underline{\nabla}u,\mathcal{K}\underline{\nabla}v\rangle_{\mathcal{L}^2}=\langle \underline{\nabla}u,\mathcal{K}^\intercal\mathcal{K}\underline{\nabla}v\rangle_{\mathcal{L}^2},
$$
 and therefore
\begin{equation*}
\langle T^2u,v\rangle_{L^2}=\left\langle \underline{\nabla}u,\mathcal{K}^\intercal\mathcal{K}\underline{\nabla}v\right\rangle_{\mathcal{L}^2} - \sum_{i=1}^n \langle \underline{\nabla}u,\underline{Z}_{i}e_iv\rangle_{\mathcal{L}^2}- \sum_{i=1}^n \sum_{l,m=1}^n\left\langle \nu_l K_{im}\partial_{x_m}u,K_{il} v\right\rangle_{L^2(\partial\Omega)},
\end{equation*}
where $\underline{Z}_i:=(Z_{i1},\dots,Z_{in})^\intercal$.
Moreover, for $u,v\in H^1(\Omega)$, by \eqref{eq:Clifford Cauchy Schwarz} and $\overline{e_i}=-e_i$,
\[
\langle Tu,v\rangle_{L^2}=\sum_{i=1}^n\sum_{m=1}^n\Big\langle e_iK_{im}\partial_{x_m}u,v\Big\rangle_{L^2}=-\sum_{i=1}^n\langle\underline{\nabla}u,\underline{K}_ie_iv\rangle_{\mathcal{L}^2},\qquad \underline{K}_i:=(K_{i1},\dots,K_{in})^\intercal.
\]
Hence the weak formulation of the problem $Q_s[T]u=(T^2-2s_0T+|s|^2)u=f$ is given by the form
\begin{align}\notag
q_s(u,v) &:= \left\langle \underline{\nabla}u,\mathcal{K}^\intercal\mathcal{K}\underline{\nabla}v\right\rangle_{\mathcal{L}^2} + \sum_{i=1}^n \langle \underline{\nabla}u,(2s_0\underline{K}_{i}-\underline{Z}_{i})e_iv\rangle_{\mathcal{L}^2}+|s|^2 \langle u,v\rangle_{L^2}\\ \label{eq:q_s bilinear form}
&\quad- \sum_{i=1}^n \sum_{l,m=1}^n\left\langle \nu_l K_{im}\partial_{x_m}u,K_{il} v\right\rangle_{L^2(\partial\Omega)}.
\end{align}
The form $q_s$ consists of a principal part, which provides coercivity through \eqref{eq:m_K constant}; a first order part, which contains the term linear in $s_0$ and all the derivatives of $\mathcal{K}$; a zero order part $|s|^2\langle u,v\rangle_{L^2}$; and a boundary integral, which vanishes for Dirichlet conditions (Section~\ref{sec:dirichlet}) and becomes a Robin term in Section~\ref{sec:robin}.

\section{Dirichlet boundary conditions}
\label{sec:dirichlet}

In this section we study the weak formulation of the problem
\begin{equation}
\label{eq:boundary value problem}
\begin{cases}
Q_s[T]u(x) = (T^2-2s_0T + |s|^2)u(x) = f(x), \quad x \in \Omega,\\
u(x)=0, \quad x \in \partial \Omega.
\end{cases}
\end{equation}
With Dirichlet boundary conditions the boundary integral in \eqref{eq:q_s bilinear form} vanishes, and for every $s \in \mathbb{R}^{n+1}$ the form becomes
\begin{equation}
\label{eq:q_s bilinear form Dirichlet}
q_s^D(u,v) := \left\langle \underline{\nabla}u,\mathcal{K}^\intercal\mathcal{K}\underline{\nabla}v\right\rangle_{\mathcal{L}^2} + \sum_{i=1}^n \langle \underline{\nabla}u,(2s_0\underline{K}_{i}-\underline{Z}_{i})e_iv\rangle_{\mathcal{L}^2}+|s|^2 \langle u,v\rangle_{L^2},
\end{equation}
with $\operatorname{dom} q_s^D:= H^1_0(\Omega) \times H^1_0 (\Omega)$. Hence we will look for paravectors $s \in \mathbb{R}^{n+1}$ such that for every $f \in L^2(\Omega)$ there exists a unique $u_f \in H^1_0(\Omega)$ which satisfies
\begin{equation*}
q_s^D(u,v)= \langle f,v\rangle_{L^2}, \quad \text{for all $v \in H^1_0(\Omega)$}.
\end{equation*}

\subsection{A quadratic form in two real variables}
The whole analysis of this section (and of the Robin case in Section~\ref{sec:robin}) rests on one elementary observation: after the standard estimates, the scalar part $\operatorname{Sc}q_s(u,u)$ is bounded from below by a \emph{quadratic form in the two real numbers} $X=\Vert u\Vert_D$ and $Y=\Vert u\Vert_{L^2}$. All the information we need (coercivity, $L^2$-bound, $\Vert\cdot\Vert_D$-bound) is then obtained by completing the square in this two-variable quadratic form.
We collect these facts in the following known lemma that is crucial for our considerations.

\begin{lemma}\label{lem_Quadratic_form}
Let $A,B,C\in\mathbb{R}$ with
\begin{equation}\label{Eq_Quadratic_form_assumption}
A>0\qquad\text{and}\qquad AC-B^2>0,
\end{equation}
(which implies $C>0$) and consider the quadratic form
\begin{equation*}
Q(X,Y):=AX^2-2BXY+CY^2,\qquad X,Y\in\mathbb{R}.
\end{equation*}
Then for every $X,Y\in\mathbb{R}$ the following three lower bounds hold:
\begin{align}
Q(X,Y)&\geq\Big(C-\frac{B^2}{A}\Big)Y^2, \label{Eq_Quadratic_form_1} \\
Q(X,Y)&\geq\Big(A-\frac{B^2}{C}\Big)X^2, \label{Eq_Quadratic_form_2} \\
Q(X,Y)&\geq\lambda\,(X^2+Y^2),\qquad\text{where }\lambda:=\frac{1}{2}\Big(A+C-\sqrt{(A-C)^2+4B^2}\Big). \label{Eq_Quadratic_form_3}
\end{align}
All three constants $C-\frac{B^2}{A}$, $A-\frac{B^2}{C}$ and $\lambda$ are strictly positive.
\end{lemma}

\begin{proof}
First of all, from $A>0$ and $AC>B^2\geq 0$ we get $C>0$. \medskip

First, we prove \eqref{Eq_Quadratic_form_1}. We complete the square with respect to the variable $X$:
\begin{equation*}
Q(X,Y)=A\Big(X^2-\frac{2B}{A}XY+\frac{B^2}{A^2}Y^2\Big)+\Big(C-\frac{B^2}{A}\Big)Y^2=A\Big(X-\frac{B}{A}Y\Big)^2+\Big(C-\frac{B^2}{A}\Big)Y^2.
\end{equation*}
Since $A>0$, the first term is nonnegative and can be dropped, which gives \eqref{Eq_Quadratic_form_1}. Moreover, we have
$$C-\frac{B^2}{A}=\frac{AC-B^2}{A}>0.$$ \medskip

In the same way, to prove \eqref{Eq_Quadratic_form_2}, completing the square with respect to $Y$ gives
\begin{equation*}
Q(X,Y)=C\Big(Y-\frac{B}{C}X\Big)^2+\Big(A-\frac{B^2}{C}\Big)X^2\geq\Big(A-\frac{B^2}{C}\Big)X^2,
\end{equation*}
because $C>0$. Moreover $A-\frac{B^2}{C}=\frac{AC-B^2}{C}>0$. \medskip

Finally we show \eqref{Eq_Quadratic_form_3}. The number $\lambda$ is the smaller root of the polynomial
\begin{equation*}
p(t):=(A-t)(C-t)-B^2=t^2-(A+C)t+(AC-B^2),
\end{equation*}
whose discriminant $(A+C)^2-4(AC-B^2)=(A-C)^2+4B^2$ is nonnegative. Since $\sqrt{(A-C)^2+4B^2}\geq|A-C|$, we have
\begin{equation*}
\lambda\leq\frac{1}{2}\big(A+C-|A-C|\big)=\min\{A,C\},\qquad\text{i.e.}\qquad A-\lambda\geq 0\quad\text{and}\quad C-\lambda\geq 0.
\end{equation*}
Since $p(\lambda)=0$, we also have $(A-\lambda)(C-\lambda)=B^2$, i.e. $|B|=\sqrt{A-\lambda}\,\sqrt{C-\lambda}$. Consequently
\begin{align*}
Q(X,Y)-\lambda(X^2+Y^2)&=(A-\lambda)X^2-2BXY+(C-\lambda)Y^2 \\
&\geq(A-\lambda)X^2-2\sqrt{A-\lambda}\sqrt{C-\lambda}\,|X||Y|+(C-\lambda)Y^2 \\
&=\big(\sqrt{A-\lambda}\,|X|-\sqrt{C-\lambda}\,|Y|\big)^2\geq 0,
\end{align*}
which is \eqref{Eq_Quadratic_form_3}. Finally, the two roots of $p$ have sum $A+C>0$ and product $AC-B^2>0$, hence both roots are positive, in particular $\lambda>0$.
\end{proof}

The next consequence of Lemma~\ref{lem_Quadratic_form} is the abstract form of all the resolvent estimates of this paper. It will be applied with $X=\|u_f\|_D$, $Y=\|u_f\|_{L^2}$ and $F=\|f\|_{L^2}$, where $u_f$ is the weak solution with datum $f$.

\begin{lemma}\label{lem_apriori}
Let $A,B,C$ satisfy \eqref{Eq_Quadratic_form_assumption}, let $\lambda$ be as in \eqref{Eq_Quadratic_form_3}, and let $X,Y,F\geq 0$ be such that
\begin{equation}\label{Eq_apriori_assumption}
Q(X,Y)\leq F\,Y.
\end{equation}
Then
\begin{equation}\label{Eq_apriori}
Y\leq\frac{A\,F}{AC-B^2},\qquad X\leq\frac{\sqrt{AC}\,F}{AC-B^2},\qquad \sqrt{X^2+Y^2}\leq\frac{F}{\lambda}.
\end{equation}
\end{lemma}

\begin{proof}
If $Y=0$, the first inequality is trivial. Otherwise, combining
\eqref{Eq_Quadratic_form_1} and \eqref{Eq_apriori_assumption} yields
\[
\frac{AC-B^2}{A}Y^2\leq FY,
\]
and the desired inequality follows by dividing by $Y$. By \eqref{Eq_Quadratic_form_2}, \eqref{Eq_apriori_assumption} and the first estimate, we find
\[\frac{AC-B^2}{C}X^2\leq FY\leq\frac{AF^2}{AC-B^2},\]
which gives
\[X^2\leq\frac{ACF^2}{(AC-B^2)^2}.\]
Finally, by \eqref{Eq_Quadratic_form_3} and \eqref{Eq_apriori_assumption}, it follows
\[\lambda(X^2+Y^2)\leq FY\leq F\sqrt{X^2+Y^2}.\]
\end{proof}

\subsection{Solvability outside a double sector}

First, we recall the Sobolev inequality in the Clifford setting, which holds on every open set and whose optimal constant $C_S$ was computed in \cite{Talenti1976BestConstSobolev}.

\begin{lemma}[Sobolev inequality]\label{lem_Sobolev_inequality}
Let $n\geq 3$ and let $\Omega\subseteq\mathbb{R}^n$ be an open set. Then
\begin{equation}
\Vert u\Vert_{L^{\frac{2n}{n-2}}}\leq C_S\Vert u\Vert_D,\qquad u\in H_0^1(\Omega),
\end{equation}
where $$C_S=\frac{1}{\sqrt{\pi n(n-2)}}\left(\frac{\Gamma(n)}{\Gamma(\frac{n}{2})}\right)^{\frac{1}{n}}.$$
\end{lemma}

\begin{proof}
Extending $u$ by zero outside $\Omega$ we obtain a function in $H^1(\mathbb{R}^n)$ with the same norms \cite[Lemma~3.27]{AdamsFournier2003}, so we can assume $\Omega=\mathbb{R}^n$. For real valued functions the inequality is \cite{Talenti1976BestConstSobolev}, now let $u=\sum_Au_Ae_A$ and set $2^*:=\frac{2n}{n-2}$; since $\frac{2^*}{2}=\frac{n}{n-2}\geq1$, Minkowski's inequality in $L^{\frac{n}{n-2}}$ gives
\[
\|u\|_{L^{2^*}}^2=\Big\|\sum_Au_A^2\Big\|_{L^{\frac{n}{n-2}}}\leq\sum_A\|u_A^2\|_{L^{\frac{n}{n-2}}}=\sum_A\|u_A\|_{L^{2^*}}^2\leq C_S^2\sum_A\sum_{i=1}^n\Big\|\partial_{x_i}u_A\Big\|_{L^2}^2=C_S^2\|u\|_D^2.\qedhere
\]
\end{proof}

Throughout the rest of this section we set
\begin{equation}\label{eq:c_K}
c_\mathcal{K}:=m_\mathcal{K}-C_SM'_\mathcal{K}.
\end{equation}

\begin{lemma}\label{lem:basic Dirichlet}
For every $s\in\mathbb{R}^{n+1}$ and $u,v\in H^1_0(\Omega)$ the following hold:
\begin{enumerate}[label*=\emph{(\roman*)}]
\item $\displaystyle\sum_{i=1}^n \|\underline{K}_ie_iv\|_{\mathcal{L}^2}\le M_{\mathcal{K}}\|v\|_{L^2}$ and $\displaystyle\sum_{i=1}^n \|\underline{Z}_i e_i v\|_{\mathcal{L}^2}\le C_S M_{\mathcal{K}}'\|v\|_D$,
\medskip
\item $\|\mathcal{K}\underline{\nabla}u\|_{\mathcal{L}^2}\leq M_\mathcal{K}\|u\|_D$ and $\operatorname{Sc}\langle\underline{\nabla}u,\mathcal{K}^\intercal\mathcal{K}
    \underline{\nabla}u\rangle_{\mathcal{L}^2}\geq m_\mathcal{K}\|u\|_D^2$,
\medskip
\item \emph{(boundedness)} $$\displaystyle|q_s^D(u,v)|\le2^{\frac{n}{2}}(M_\mathcal{K}^2
    +2|s_0|M_\mathcal{K}+C_{S}M_\mathcal{K}'+|s|^2)\|u\|_{H^1}\|v\|_{H^1},$$
\medskip
\item \emph{(lower bound)} with $X:=\|u\|_D$ and $Y:=\|u\|_{L^2}$,
\begin{equation}\label{eq:lower bound Dirichlet}
\operatorname{Sc}q_s^D(u,u)\geq c_\mathcal{K}X^2-2|s_0|M_\mathcal{K}XY+|s|^2Y^2.
\end{equation}
\end{enumerate}
\end{lemma}

\begin{proof}
(i) By Lemma~\ref{lem:Clifford norms}(ii), $|K_{im}e_iv|=|K_{im}||v|$, hence
\[
\|\underline{K}_ie_iv\|_{\mathcal{L}^2}=\left(\sum_{m=1}^n\int_\Omega |K_{im}|^2|v|^2\right)^{1/2}\le \left( \sum_{m=1}^n \|K_{im}\|_\infty^2\right)^{1/2}\|v\|_{L^2},
\]
and summing over $i$ gives the first inequality by \eqref{eq:Kij is L-infinity}. Since $Z_{im}$ and $e_i$ are 1-vectors, Lemma~\ref{lem:Clifford norms}(ii) again gives $|Z_{im}e_i v| = |Z_{im}| |v|$, then by the H\"older inequality with exponents $\frac{n}{2}$ and $\frac{n}{n-2}$, by Lemma~\ref{lem_Sobolev_inequality} and by \eqref{eq:modulus Zim}, we get
\[
\|Z_{im}e_iv\|_{L^2}^2=\int_\Omega|Z_{im}|^2|v|^2\,dx\leq\big\||Z_{im}|^2\big\|_{L^{\frac{n}{2}}}\|v\|_{L^{\frac{2n}{n-2}}}^2\leq C_S^2\big\||Z_{im}|^2\big\|_{L^{\frac{n}{2}}}\|v\|_D^2 .
\]
Summing over $m$, taking the square root and summing over $i$ gives the second inequality by \eqref{eq:M_K' constant}.

\medskip

(ii) Since the $K_{im}$ are real, the triangle and Cauchy-Schwarz inequalities give pointwise
\[
\left|\sum_{m=1}^nK_{im}\partial_{x_m} u\right|\leq\left(\sum_{m=1}^nK_{im}^2\right)^{1/2}\left(\sum_{m=1}^n|\partial_{x_m}u|^2\right)^{1/2},
\]
 hence
\[\|\mathcal{K}\underline{\nabla}u\|_{\mathcal{L}^2}^2\leq\sum_{i,m}\|K_{im}\|_\infty^2\|u\|_D^2\leq M_\mathcal{K}^2\|u\|_D^2.\]
  For the second inequality write
\[
  \underline{w}:=\underline{\nabla}u
\]
  and
\[\underline{w}_A:=((w_1)_A,\dots,(w_n)_A)^\intercal.\]
Since $\mathcal{K}$ is real, it holds
\[((\mathcal{K}^\intercal\mathcal{K}\underline{w})_m)_A=(\mathcal{K}^\intercal\mathcal{K}\underline{w}_A)_m,\]
then by Lemma~\ref{lem:Clifford norms}(i) and \eqref{eq:m_K constant}
\begin{equation}\label{eq:lower bound m_k l2 product}
\operatorname{Sc} \left\langle \underline{w},\mathcal{K}^\intercal \mathcal{K} \underline{w}\right\rangle_{\mathcal{L}^2} = \sum_{A \in \mathcal{A}} \int_\Omega \underline{w}_A^\intercal \mathcal{K}^\intercal \mathcal{K} \underline{w}_A\,dx\ge m_\mathcal{K}\sum_{A\in\mathcal{A}}\int_\Omega \sum_{m=1}^n (w_m)_A^2\,dx = m_{\mathcal{K}} \|\underline{w}\|_{\mathcal{L}^2}^2.
\end{equation}

\medskip

(iii) By \eqref{eq:Clifford Cauchy Schwarz}, $\langle\underline{\nabla}u,\mathcal{K}^\intercal\mathcal{K}\underline{\nabla}v\rangle_{\mathcal{L}^2}=\langle\mathcal{K}\underline{\nabla}u,\mathcal{K}\underline{\nabla}v\rangle_{\mathcal{L}^2}$, (i) and (ii),
\begin{align*}
|q_s^D(u,v)|&\le 2^{\frac{n}{2}}\Big( M_{\mathcal{K}}^2 \|u\|_D \|v\|_D + \|u\|_D \big(2|s_0|M_{\mathcal{K}}\|v\|_{L^2}+C_S M_{\mathcal{K}}'\|v\|_D\big) + |s|^2 \|u\|_{L^2}\|v\|_{L^2}\Big),
\end{align*}
and each norm on the right-hand side is bounded by the corresponding $H^1$-norm.

(iv) By the real Cauchy-Schwarz inequality in \eqref{eq:Clifford Cauchy Schwarz} (so that, differently from (iii), no factor $2^{\frac{n}{2}}$ appears), (i) and (ii),
\begin{align*}
\operatorname{Sc}q_s^D(u,u)&\geq m_\mathcal{K}X^2-2|s_0|X\sum_{i=1}^n\|\underline{K}_ie_iu\|_{\mathcal{L}^2}-X\sum_{i=1}^n\|\underline{Z}_ie_iu\|_{\mathcal{L}^2}+|s|^2Y^2\\
&\geq (m_\mathcal{K}-C_SM'_\mathcal{K})X^2-2|s_0|M_\mathcal{K}XY+|s|^2Y^2.\qedhere
\end{align*}
\end{proof}

We can now proceed to establish the existence of a vertical double sector in $\mathbb{R}^{n+1}$ on which the problem admits a unique weak solution, and to derive the corresponding a priori estimates for the $L^2$- and $D$-norms of the solution.

\begin{theorem}\label{thm:bisectoriality estimates}
Let the bounds of the coefficients satisfy
$m_{\mathcal{K}}>C_S M_{\mathcal{K}}'$, i.e. $c_\mathcal{K}>0$,
and set
\begin{equation*}
\alpha_{\mathcal{K}}:= \frac{M_{\mathcal{K}}}{\sqrt{c_\mathcal{K}}}=\frac{M_{\mathcal{K}}}{\sqrt{m_{\mathcal{K}}-C_S M_{\mathcal{K}}'}}.
\end{equation*}
Let $s \in \mathbb{R}^{n+1}$ satisfy
\begin{equation}
\label{eq:inequality bisector s}
|s| > \alpha_\mathcal{K} |s_0|.
\end{equation}
Then for every $f \in L^2(\Omega)$ there exists a unique $u_f \in H^1_0(\Omega)$ such that
\begin{equation}\label{eq:weak formulation bvp}
q_s^D(u_f,v)= \langle f,v\rangle_{L^2}, \quad \text{for all $v \in H^1_0(\Omega)$}.
\end{equation}
Moreover, the following estimates hold:
\begin{equation}\label{eq:bound L2 D norms}
\|u_f\|_{L^2} \le \frac{\|f\|_{L^2}}{|s|^2-\alpha_{\mathcal{K}}^2s_0^2},\qquad\|u_f\|_{D} \le \frac{\alpha_{\mathcal{K}}|s|\,\|f\|_{L^2}}{M_{\mathcal{K}}(|s|^2-\alpha_{\mathcal{K}}^2s_0^2)},
\end{equation}
and
\begin{equation}\label{eq:bound H1 Dirichlet}
\|u_f\|_{H^1}\leq\frac{2\|f\|_{L^2}}{|s|^2+c_\mathcal{K}-\sqrt{(|s|^2-c_\mathcal{K})^2+4s_0^2M_\mathcal{K}^2}}.
\end{equation}
\end{theorem}

\begin{proof}
We apply Lemma~\ref{lem_Quadratic_form} with
\[
A:=c_\mathcal{K},\qquad B:=|s_0|M_\mathcal{K},\qquad C:=|s|^2.
\]
Then $A>0$ and, since $c_\mathcal{K}\alpha_\mathcal{K}^2=M_\mathcal{K}^2$,
\[
AC-B^2=c_\mathcal{K}|s|^2-s_0^2M_\mathcal{K}^2=c_\mathcal{K}\big(|s|^2-\alpha_\mathcal{K}^2s_0^2\big)>0
\]
by \eqref{eq:inequality bisector s}. Thus \eqref{Eq_Quadratic_form_assumption} holds, and the constant in \eqref{Eq_Quadratic_form_3} is
\[
\lambda_s=\frac{1}{2}\Big(|s|^2+c_\mathcal{K}-\sqrt{(|s|^2-c_\mathcal{K})^2+4s_0^2M_\mathcal{K}^2}\Big)>0.
\]
By Lemma~\ref{lem:basic Dirichlet}(iv) and \eqref{Eq_Quadratic_form_3}, for every $u\in H^1_0(\Omega)$, it holds
\begin{equation}\label{eq:coercivity Dirichlet}
\operatorname{Sc}q_s^D(u,u)\geq Q(\|u\|_D,\|u\|_{L^2})\geq\lambda_s\big(\|u\|_D^2+\|u\|_{L^2}^2\big)=\lambda_s\|u\|_{H^1}^2,
\end{equation}
i.e. $\operatorname{Sc}q_s^D$ is coercive. By Lemma~\ref{lem:basic Dirichlet}(iii) the form $q_s^D$ is bounded, and by \eqref{eq:Clifford Cauchy Schwarz} the right-linear functional $H^1_0(\Omega)\ni v\mapsto\langle f,v\rangle_{L^2}$ satisfies
$$
|\langle f,v\rangle_{L^2}|\leq2^{\frac{n}{2}}\|f\|_{L^2}\|v\|_{H^1}.
$$
 The Lax--Milgram lemma in Hilbert modules \cite[Lemma~2.2]{ColomboMantovaniSchlosser2024Gradient} gives a unique $u_f\in H^1_0(\Omega)$ satisfying \eqref{eq:weak formulation bvp}.

Choosing $v=u_f$ in \eqref{eq:weak formulation bvp}, taking scalar parts and using \eqref{eq:Clifford Cauchy Schwarz} and \eqref{eq:coercivity Dirichlet},with
$$X=\|u_f\|_D,  \ \ \ Y=\|u_f\|_{L^2},
$$
 we get
\[
Q(X,Y)\leq\operatorname{Sc}q_s^D(u_f,u_f)=\operatorname{Sc}\langle f,u_f\rangle_{L^2}\leq\|f\|_{L^2}\,Y.
\]
Lemma~\ref{lem_apriori} with $F=\|f\|_{L^2}$ gives
\[
\|u_f\|_{L^2}\leq\frac{c_\mathcal{K}\|f\|_{L^2}}{c_\mathcal{K}(|s|^2-\alpha_\mathcal{K}^2s_0^2)},\qquad \|u_f\|_D\leq\frac{\sqrt{c_\mathcal{K}}\,|s|\,\|f\|_{L^2}}{c_\mathcal{K}(|s|^2-\alpha_\mathcal{K}^2s_0^2)}=\frac{\alpha_\mathcal{K}|s|\,\|f\|_{L^2}}{M_\mathcal{K}(|s|^2-\alpha_\mathcal{K}^2s_0^2)},
\]
where we used $\frac{1}{\sqrt{c_\mathcal{K}}}=\frac{\alpha_\mathcal{K}}{M_\mathcal{K}}$, and $\|u_f\|_{H^1}\leq\frac{\|f\|_{L^2}}{\lambda_s}$, which is \eqref{eq:bound H1 Dirichlet}.
\end{proof}

\begin{remark}\label{rem:alpha bigger than one}
The constant $\alpha_\mathcal{K}$ satisfies $\alpha_\mathcal{K}\geq\sqrt{n}>1$. Indeed, for every $x\in\Omega$, denoting by $\lambda_1(x),\dots,\lambda_n(x)$ the eigenvalues of $\mathcal{K}^\intercal(x)\mathcal{K}(x)$, we have
\[
n\,m_\mathcal{K}\leq\sum_{k=1}^n\lambda_k(x)=\operatorname{tr}(\mathcal{K}^\intercal(x)\mathcal{K}(x))=\sum_{i,m=1}^nK_{im}(x)^2\leq\sum_{i=1}^n\sum_{m=1}^n\|K_{im}\|_\infty^2\leq M_\mathcal{K}^2,
\]
where the last inequality is $\sum_ia_i^2\leq(\sum_ia_i)^2$ for $a_i:=(\sum_m\|K_{im}\|_\infty^2)^{1/2}\geq0$. Since $M'_\mathcal{K}\geq0$, we have $c_\mathcal{K}\leq m_\mathcal{K}$, and hence $\alpha_\mathcal{K}\geq\frac{M_\mathcal{K}}{\sqrt{m_\mathcal{K}}}\geq\sqrt{n}$. In particular the angle
\begin{equation}\label{eq:definition omega_K}
\omega_{\mathcal{K}}:= \arctan{\left(\sqrt{\alpha_{\mathcal{K}}^2-1}\right)}
\end{equation}
is well defined and belongs to $(0,\frac{\pi}{2})$. Since $\cos\omega_\mathcal{K}=\frac{1}{\alpha_\mathcal{K}}$, writing $s=re^{J\theta}$ we have $|s_0|=r|\cos\theta|$, hence
\begin{equation}\label{eq:sector identity}
\{s\in\mathbb{R}^{n+1}\;|\;|s|\leq\alpha_\mathcal{K}|s_0|\}=\overline{D_{\omega_\mathcal{K}}}.
\end{equation}
\end{remark}

\begin{remark}[Geometric picture]\label{rem:pictures}
All the conditions on $s$ appearing in this paper depend only on $s_0$ and $|s|$ (or, equivalently, on $s_0$ and $|\vec{s}|$). Consequently, the sets defined by these conditions are axially symmetric and can therefore be fully described by their intersection with any fixed plane $\mathbb{C}_J$, $J\in\mathbb{S}$. Writing $s=x+Jy$, with $x,y\in\mathbb{R}$, and recalling that $|s|^2=x^2+y^2$, condition \eqref{eq:inequality bisector s} can be rewritten as $|y|>\tan(\omega_\mathcal{K}),|x|$.

In the figures below, we represent the corresponding regions in some $\mathbb{C}_J$-plane. The regions in which the weak problem is uniquely solvable are coloured in blue, while the remaining regions are coloured in red. The numerical values used in the figures are chosen for illustrative purposes only.
\end{remark}

\begin{figure}[ht]
\centering
\begin{tikzpicture}[scale=1.05]
\begin{scope}
\clip (-2.6,-2.6) rectangle (2.6,2.6);
\fill[blue!18] (-2.6,-2.6) rectangle (2.6,2.6);
\fill[red!10] (0,0) -- (-60:5) arc (-60:60:5) -- cycle;
\fill[red!10] (0,0) -- (120:5) arc (120:240:5) -- cycle;
\draw[densely dashed,blue!80!black] (60:5) -- (240:5);
\draw[densely dashed,blue!80!black] (-60:5) -- (120:5);
\end{scope}
\draw[-{Stealth[length=2mm]},thin] (-2.8,0) -- (2.9,0) node[below left] {\small $s_0=x$};
\draw[-{Stealth[length=2mm]},thin] (0,-2.25) -- (0,3.1) node[below left] {\small $Jy$};
\node[anchor=north east] at (2.8,2.8) {\small $\mathbb{C}_J$};
\draw[->] (0.9,0) arc (0:60:0.9);
\node at (25:1.15) {\small $\omega_\mathcal{K}$};
\node[fill=blue!18,inner sep=1.5pt] at (0,2.05) {\small $|s|>\alpha_\mathcal{K}|s_0|$};
\node[fill=blue!18,inner sep=1.5pt] at (0,-2.25) {\small weakly solvable};
\node at (1.85,0.45) {\small $\overline{D_{\omega_\mathcal{K}}}$};
\node at (-1.85,0.45) {\small $\overline{D_{\omega_\mathcal{K}}}$};
\end{tikzpicture}
\caption{Dirichlet boundary conditions, Theorem~\ref{thm:bisectoriality estimates}: region in the plane $\mathbb{C}_J$ where unique solvability of the weak problem is guaranteed (blue). This region is the complement in $\mathbb{C}J$ of the closed double sector $\overline{D{\omega{\mathcal{K}}}}$, where $\omega_{\mathcal{K}}=\arctan\sqrt{\alpha_{\mathcal{K}}^2-1}$ (here $\alpha_{\mathcal{K}}=2$, i.e., $\omega_{\mathcal{K}}=\frac{\pi}{3}$). By Remark~\ref{rem:alpha bigger than one}, $\omega_{\mathcal{K}}\geq\arctan\sqrt{n-1}$. The bounds \eqref{eq:bound L2 D norms} blow up as $s$ approaches the boundary lines $|y|=\tan(\omega_{\mathcal{K}})|x|$.}
\label{fig:dirichlet}
\end{figure}
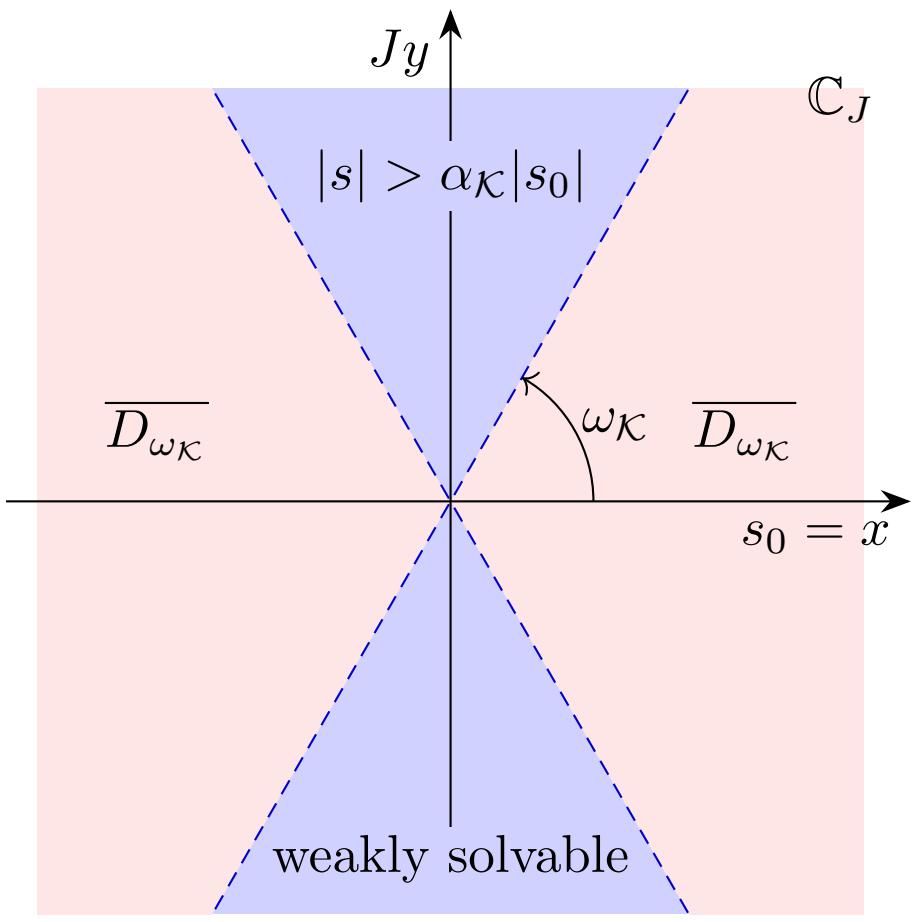

\subsection{Domains of finite width or of finite measure}
If $\Omega$ is bounded in at least one direction or has finite measure, the Poincar\'e inequality
\begin{equation}\label{eq:Poincare}
\|u\|_{L^2}\leq C_P\|u\|_D,\qquad u\in H^1_0(\Omega),
\end{equation}
holds for some $C_P>0$, see \cite[(7.44)]{GilbargTrudinger2001Elliptic} for domains of finite measure and \cite[Theorem~6.30]{AdamsFournier2003} for domains bounded in one direction; for Clifford-valued functions it follows by applying the scalar inequality to each component $u_A$ and summing over $A\in\mathcal{A}$. Combined with Lemma~\ref{lem_Quadratic_form}, it allows us to include a neighbourhood of the origin in the solvability region.

\begin{proposition}\label{prop:strip}
Let $\Omega \subseteq \mathbb{R}^n$ be an open set which is either bounded in one direction or of finite measure, let $C_P$ be as in \eqref{eq:Poincare}, and assume
$c_\mathcal{K}=m_{\mathcal{K}} - C_S M_{\mathcal{K}}'>0$.
Let $s \in \mathbb{R}^{n+1}$ satisfy
\begin{equation}
\label{eq:strip conditions}
C_P^2|s|^2<c_\mathcal{K}\qquad\text{and}\qquad 2C_PM_\mathcal{K}|s_0|<c_\mathcal{K}+C_P^2|s|^2.
\end{equation}
Then for every $f \in L^2(\Omega)$ there exists a unique $u_f \in H^1_0(\Omega)$ such that
\begin{equation*}
q_s^D(u_f,v)= \langle f,v\rangle_{L^2}, \quad \text{for all $v \in H^1_0(\Omega)$},
\end{equation*}
and
\begin{equation}\label{eq:strip estimate}
\|u_f\|_{L^2}\leq\frac{2C_P^2\big(c_\mathcal{K}+C_P^2|s|^2\big)\|f\|_{L^2}}{\big(c_\mathcal{K}+C_P^2|s|^2\big)^2-4C_P^2M_\mathcal{K}^2s_0^2}.
\end{equation}
\end{proposition}

\begin{proof}
Let $u\in H^1_0(\Omega)$, $X:=\|u\|_D$, $Y:=\|u\|_{L^2}$, and set $\varepsilon:=\frac{1}{2}(c_\mathcal{K}-C_P^2|s|^2)$, which belongs to $(0,\frac{c_\mathcal{K}}{2}]$ by \eqref{eq:strip conditions}. By \eqref{eq:Poincare}, we have
$$\varepsilon X^2\geq\frac{\varepsilon}{C_P^2}Y^2,
$$ hence Lemma~\ref{lem:basic Dirichlet}(iv) gives
\[
\operatorname{Sc}q_s^D(u,u)\geq(c_\mathcal{K}-\varepsilon)X^2-2|s_0|M_\mathcal{K}XY+\Big(|s|^2+\frac{\varepsilon}{C_P^2}\Big)Y^2=AX^2-2BXY+CY^2,
\]
with
\[
A:=c_\mathcal{K}-\varepsilon=\frac{c_\mathcal{K}+C_P^2|s|^2}{2},\qquad B:=|s_0|M_\mathcal{K},\qquad C:=|s|^2+\frac{\varepsilon}{C_P^2}=\frac{c_\mathcal{K}+C_P^2|s|^2}{2C_P^2}.
\]
Then $A>0$ and
\[
AC-B^2=\frac{(c_\mathcal{K}+C_P^2|s|^2)^2-4C_P^2M_\mathcal{K}^2s_0^2}{4C_P^2}>0
\]
by the second condition in \eqref{eq:strip conditions}. Therefore Lemma~\ref{lem_Quadratic_form} applies, and exactly as in the proof of Theorem~\ref{thm:bisectoriality estimates} we obtain the coercivity $\operatorname{Sc}q_s^D(u,u)\geq\lambda\|u\|_{H^1}^2$, with $\lambda>0$ given by \eqref{Eq_Quadratic_form_3}, the existence and uniqueness of $u_f$ by \cite[Lemma~2.2]{ColomboMantovaniSchlosser2024Gradient}, and, by Lemma~\ref{lem_apriori}, we obtain
$$\|u_f\|_{L^2}\leq\frac{A\|f\|_{L^2}}{AC-B^2},$$  which is \eqref{eq:strip estimate}.
\end{proof}

Combining Theorem~\ref{thm:bisectoriality estimates} and Proposition~\ref{prop:strip} we obtain an explicit description of the solvability region. For $\rho_\mathcal{K}:=\frac{\sqrt{c_\mathcal{K}}}{C_P}$ consider the closed balls of $\mathbb{R}^{n+1}$
\[
\overline{B_\pm}:=\Big\{s\in\mathbb{R}^{n+1}\;\Big|\;\Big(s_0\mp\frac{M_\mathcal{K}}{C_P}\Big)^2+|\vec{s}|^2\leq\frac{M_\mathcal{K}^2-c_\mathcal{K}}{C_P^2}\Big\},
\]
which are well defined since $M_\mathcal{K}^2>c_\mathcal{K}$ by Remark~\ref{rem:alpha bigger than one}, and the closed set
\begin{equation}\label{eq:Sigma_P}
\Sigma_P:=\overline{B_+}\cup\overline{B_-}\cup\big\{s\in\overline{D_{\omega_\mathcal{K}}}\;\big|\;|s|\geq\rho_\mathcal{K}\big\}.
\end{equation}

\begin{corollary}\label{cor:strip}
Under the assumptions of Proposition~\ref{prop:strip}, for every $s\in\mathbb{R}^{n+1}\setminus\Sigma_P$ and every $f\in L^2(\Omega)$ there exists a unique weak solution $u_f\in H^1_0(\Omega)$ of \eqref{eq:boundary value problem}. Moreover $\Sigma_P\subseteq\overline{D_{\omega_\mathcal{K}}}$, and $\Sigma_P$ does not intersect the vertical strip
\[
\Big\{s\in\mathbb{R}^{n+1}\;\Big|\;|s_0|<\frac{c_\mathcal{K}}{2M_\mathcal{K}C_P}\Big\};
\]
in particular, the origin and the segment $\big(-\frac{c_\mathcal{K}}{2M_\mathcal{K}C_P},\frac{c_\mathcal{K}}{2M_\mathcal{K}C_P}\big)$ of the real axis belong to the solvability region.
\end{corollary}

\begin{proof}
Since $|s|^2=s_0^2+|\vec{s}|^2$, expanding the square shows that
\begin{equation}\label{eq:balls}
s\in\overline{B_+}\cup\overline{B_-}\qquad\Longleftrightarrow\qquad c_\mathcal{K}+C_P^2|s|^2\leq 2C_PM_\mathcal{K}|s_0|,
\end{equation}
where for $s_0\geq0$ only $\overline{B_+}$ and for $s_0<0$ only $\overline{B_-}$ can contain $s$, because $\overline{B_\pm}\subseteq\{\pm s_0>0\}$, indeed the point in $\overline{B_+}$ closest to the origin has
\[s_0=\frac{M_\mathcal{K}-\sqrt{M_\mathcal{K}^2-c_\mathcal{K}}}{C_P}>0,\]
and, similarly, the point in $\overline{B_-}$ closest to the origin has $s_0<0$.

Let $s\notin\Sigma_P$. If $|s|>\alpha_\mathcal{K}|s_0|$, Theorem~\ref{thm:bisectoriality estimates} applies. Otherwise $s\in\overline{D_{\omega_\mathcal{K}}}$ and, since $s\notin\Sigma_P$, we have $|s|<\rho_\mathcal{K}$, i.e.
$
C_P^2|s|^2<c_\mathcal{K}$
 and $s\notin\overline{B_+}\cup\overline{B_-}$, i.e. $$2C_PM_\mathcal{K}|s_0|<c_\mathcal{K}+C_P^2|s|^2$$ by \eqref{eq:balls}. Thus \eqref{eq:strip conditions} holds and Proposition~\ref{prop:strip} applies.

If $s\in\overline{B_+}\cup\overline{B_-}$, then by \eqref{eq:balls} and the arithmetic-geometric mean inequality
$$
2\sqrt{c_\mathcal{K}}\,C_P|s|\leq c_\mathcal{K}+C_P^2|s|^2\leq2C_PM_\mathcal{K}|s_0|,
$$
 i.e. $|s|\leq\alpha_\mathcal{K}|s_0|$; hence $\Sigma_P\subseteq\overline{D_{\omega_\mathcal{K}}}$ by \eqref{eq:sector identity}.

Finally, let $$|s_0|<\frac{c_\mathcal{K}}{2M_\mathcal{K}C_P}.$$ Then
$$2C_PM_\mathcal{K}|s_0|<c_\mathcal{K}\leq c_\mathcal{K}+C_P^2|s|^2,
$$
 so $s\notin\overline{B_+}\cup\overline{B_-}$ by \eqref{eq:balls}. If moreover $|s|\geq\rho_\mathcal{K}$, then $|s|>0$ and
\[
M_\mathcal{K}^2s_0^2<\frac{c_\mathcal{K}^2}{4C_P^2}=\frac{c_\mathcal{K}\rho_\mathcal{K}^2}{4}\leq\frac{c_\mathcal{K}|s|^2}{4}<c_\mathcal{K}|s|^2,
\]
i.e. $|s|>\alpha_\mathcal{K}|s_0|$, so that $s\notin\overline{D_{\omega_\mathcal{K}}}$. Hence $s\notin\Sigma_P$.
\end{proof}
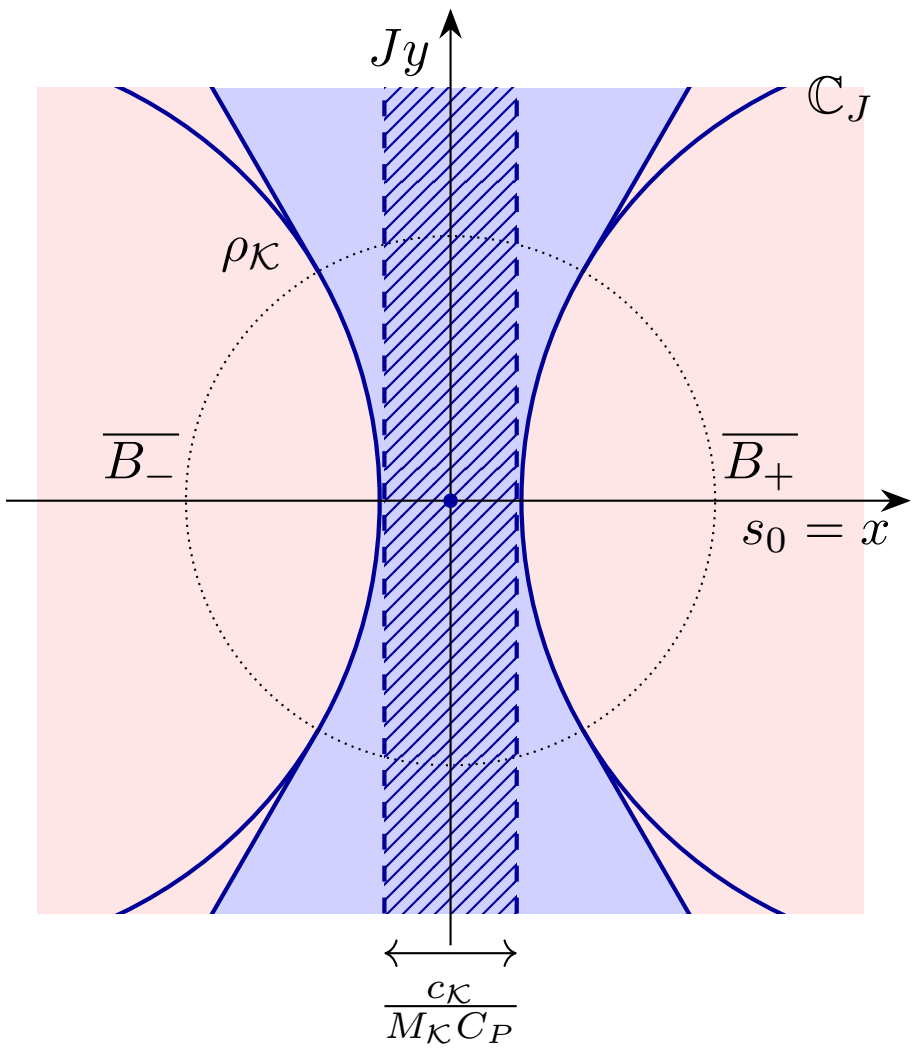
\begin{figure}[ht]
\centering
\begin{tikzpicture}[scale=1.05]
\begin{scope}
\clip (-2.6,-2.6) rectangle (2.6,2.6);
\fill[blue!18] (-2.6,-2.6) rectangle (2.6,2.6);
\fill[red!10] (-60:1.6667) arc (-60:60:1.6667) -- (60:5) arc (60:-60:5) -- cycle;
\fill[red!10] (120:1.6667) arc (120:240:1.6667) -- (240:5) arc (240:120:5) -- cycle;
\fill[red!10] (3.3333,0) circle (2.8868);
\fill[red!10] (-3.3333,0) circle (2.8868);
\draw[thick,blue!60!black] (3.3333,0) circle (2.8868);
\draw[thick,blue!60!black] (-3.3333,0) circle (2.8868);
\draw[thick,blue!60!black] (60:1.6667) -- (60:5);
\draw[thick,blue!60!black] (-60:1.6667) -- (-60:5);
\draw[thick,blue!60!black] (120:1.6667) -- (120:5);
\draw[thick,blue!60!black] (240:1.6667) -- (240:5);
\draw[densely dotted] (0,0) circle (1.6667);
\fill[pattern=north east lines,pattern color=blue!60!black] (-0.4167,-2.6) rectangle (0.4167,2.6);
\draw[thick,blue!60!black,dashed] (-0.4167,-2.6) -- (-0.4167,2.6);
\draw[thick,blue!60!black,dashed] (0.4167,-2.6) -- (0.4167,2.6);
\end{scope}
\draw[-{Stealth[length=2mm]},thin] (-2.8,0) -- (2.9,0) node[below left] {\small $s_0=x$};
\draw[-{Stealth[length=2mm]},thin] (0,-2.8) -- (0,3.1) node[below left] {\small $Jy$};
\node[anchor=north east] at (2.8,2.8) {\small $\mathbb{C}_J$};
\fill[blue!60!black] (0,0) circle (1.3pt);
\draw[<->] (-0.4167,-2.85) -- (0.4167,-2.85);
\node[below] at (0,-2.9) {\small $\frac{c_\mathcal{K}}{M_\mathcal{K}C_P}$};
\node[inner sep=1pt] at (1.95,0.25) {\small $\overline{B_+}$};
\node[inner sep=1pt] at (-1.95,0.25) {\small $\overline{B_-}$};
\node[inner sep=1pt] at (-1.25,1.55) {\small $\rho_\mathcal{K}$};
\end{tikzpicture}
\caption{Dirichlet boundary conditions on a domain bounded in one direction or of finite measure, Theorem~\ref{thm:bisectoriality estimates}, Proposition~\ref{prop:strip} and Corollary~\ref{cor:strip}: the weak problem is uniquely solvable outside the set $\Sigma_P$ of \eqref{eq:Sigma_P} (red), formed by the two closed balls $\overline{B_\pm}$ and by the part of $\overline{D_{\omega_\mathcal{K}}}$ outside the ball of radius $\rho_\mathcal{K}=\frac{\sqrt{c_\mathcal{K}}}{C_P}$ (dotted). The boundary of $\overline{B_\pm}$ is tangent to the boundary of $\overline{D_{\omega_\mathcal{K}}}$ exactly at $|s|=\rho_\mathcal{K}$. The vertical strip $|s_0|<\frac{c_\mathcal{K}}{2M_\mathcal{K}C_P}$ (hatched) is contained in the solvability region. Here $\alpha_\mathcal{K}=2$, $M_\mathcal{K}=2$, $c_\mathcal{K}=1$, $C_P=0.6$.}
\label{fig:strip}
\end{figure}

\newpage
\section{Robin-type boundary conditions}\label{sec:robin}

In this section we study the weak formulation of the spectral problem with Robin-type boundary conditions, namely
\begin{equation*}
\begin{cases}
Q_s[T]u(x)=(T^2-2s_0T+|s|^2)u(x)=f(x), &x \in \Omega,\\
\sum_{i,l,m=1}^n \nu_l(x) K_{il}(x)K_{im}(x)\partial_{x_m}u(x)+b(x)u(x)=0, & x \in \partial\Omega,
\end{cases}
\end{equation*}
where $b\in L^\infty(\partial\Omega)$ is real valued. The boundary condition can also be written as
\[
\underline{\nu}^\intercal\mathcal{K}^\intercal\mathcal{K}\underline{\nabla} u + b u =0 \quad \text{on }\partial \Omega.
\]
In this section we assume that $\Omega$ is a bounded Lipschitz domain; in particular $\Omega$ is minimally smooth, and the Dirichlet trace operator $\tau_D:H^1(\Omega)\to L^2(\partial\Omega)$, which extends componentwise for Clifford-valued functions, is bounded by \cite[Theorem~1.5.1.3]{Grisvard1985}.
For $u\in H^2(\Omega)$ satisfying the boundary condition (so that the traces of $\partial_{x_m}u$ belong to $L^2(\partial\Omega)$), since $K_{il},K_{im}$ and $b$ are real, the boundary condition gives
\[
\sum_{i,l,m=1}^n\Big\langle \nu_l K_{im}\partial_{x_m}u,K_{il} v\Big\rangle_{L^2(\partial\Omega)}=\Big\langle\sum_{i,l,m=1}^n\nu_lK_{il}K_{im}\partial_{x_m}u,v\Big\rangle_{L^2(\partial\Omega)}=-\langle b\tau_Du,\tau_Dv\rangle_{L^2(\partial\Omega)}.
\]
Plugging this into \eqref{eq:q_s bilinear form} leads, for every $s \in \mathbb{R}^{n+1}$, to
\begin{align}\notag
q^R_s(u,v) &:= \left\langle \underline{\nabla}u,\mathcal{K}^\intercal\mathcal{K}\underline{\nabla}v\right\rangle_{\mathcal{L}^2} + \sum_{i=1}^n \langle \underline{\nabla}u,(2s_0\underline{K}_{i}-\underline{Z}_{i})e_iv\rangle_{\mathcal{L}^2}+|s|^2 \langle u,v\rangle_{L^2}\\ \label{eq:q_s bilinear form Robin}
&\quad+ \langle b\tau_D u,\tau_D v\rangle_{L^2(\partial\Omega)},
\end{align}
with $\operatorname{dom} q_s^R:=H^1(\Omega)\times H^1(\Omega)$. We now look for paravectors $s \in \mathbb{R}^{n+1}$ such that for every $f \in L^2(\Omega)$ there exists a unique $u_f \in H^1(\Omega)$ satisfying
\begin{equation}\label{eq:weak solution q_S^R}
q_s^R(u_f,v) = \langle f,v\rangle_{L^2}, \quad \text{for all $v \in H^1(\Omega)$.}
\end{equation}

The form $q_s^R$ is now defined on $H^1(\Omega)$, but Lemma~\ref{lem_Sobolev_inequality} only holds on $H^1_0(\Omega)$; however, since $\Omega$ is minimally smooth, there exists a bounded extension operator $E:H^1(\Omega)\to H^1(\mathbb{R}^n)$ with $(Eu)|_\Omega=u$, see \cite[Chapter~VI, Section~3.1, Theorem~5]{Stein1970SingularIntegrals}, which again acts componentwise on Clifford-valued functions. Hence, setting $\widetilde{C}_S:=C_S\|E\|$, Lemma~\ref{lem_Sobolev_inequality} on $\mathbb{R}^n$ gives
\begin{equation}\label{eq:Sobolev H1}
\|u\|_{L^{\frac{2n}{n-2}}(\Omega)}\leq\|Eu\|_{L^{\frac{2n}{n-2}}(\mathbb{R}^n)}\leq C_S\|Eu\|_{H^1(\mathbb{R}^n)}\leq\widetilde{C}_S\|u\|_{H^1(\Omega)},\qquad u\in H^1(\Omega),
\end{equation}
and, exactly as in Lemma~\ref{lem:basic Dirichlet}(i), we obtain
\begin{equation}
    \label{eq:bound Zieiv neumann}   \sum_{i=1}^n\|\underline{Z}_ie_iv\|_{\mathcal{L}^2}\leq\widetilde{C}_SM'_\mathcal{K}\|v\|_{H^1}\quad \text{for $v\in H^1(\Omega)$.}
\end{equation}
The other inequalities in Lemma~\ref{lem:basic Dirichlet}(i)--(ii) hold for $u,v\in H^1(\Omega)$ with the same proof.

\begin{theorem}
\label{thm:weak resolvent robin case}
Let $\mathcal{K}$ satisfy \eqref{eq:Kij is L-infinity}, \eqref{eq:m_K constant}, \eqref{eq:partial derivatives Kij are L^n} and \eqref{eq:partial derivatives Kij are L^n 2}, and let $b \in L^\infty(\partial \Omega)$ be a real-valued function. Set
\begin{equation}
\label{eq:gap G kb}
G_{\mathcal{K},b}:=\widetilde{C}_SM'_{\mathcal{K}}+\|\min\{b,0\}\|_{L^\infty(\partial \Omega)}\|\tau_D\|^2,
\end{equation}
and assume
$m_{\mathcal{K}} > G_{\mathcal{K},b}$.
Let $s \in \mathbb{R}^{n+1}$ satisfy
\begin{equation}
\label{eq:bisectorial condition robin}
|s|^2 > \frac{s_0^2M^2_{\mathcal{K}}}{m_{\mathcal{K}}-G_{\mathcal{K},b}}+G_{\mathcal{K},b}.
\end{equation}
Then for every $f \in L^2(\Omega)$ there exists a unique $u_f \in H^1(\Omega)$ satisfying \eqref{eq:weak solution q_S^R}. Moreover, setting
\[
d_{s}:=(m_\mathcal{K}-G_{\mathcal{K},b})(|s|^2-G_{\mathcal{K},b})-s_0^2M_\mathcal{K}^2>0,
\]
the following estimates hold:
\begin{align}
\|u_f\|_{L^2}&\le\frac{(m_\mathcal{K}-G_{\mathcal{K},b})\|f\|_{L^2}}{d_s},\qquad \|u_f\|_D\leq\frac{\sqrt{(m_\mathcal{K}-G_{\mathcal{K},b})(|s|^2-G_{\mathcal{K},b})}\,\|f\|_{L^2}}{d_s}, \label{eq:robin estimates L2 D}\\
\|u_f\|_{H^1} &\le \frac{2\|f\|_{L^2}}{|s|^2+m_\mathcal{K}-2G_{\mathcal{K},b}-\sqrt{(|s|^2-m_{\mathcal{K}})^2+4s_0^2M_{\mathcal{K}}^2}}. \label{eq:robin estimate H1}
\end{align}
\end{theorem}

\begin{proof}
Since the trace operator $\tau_D$ is bounded, \eqref{eq:Clifford Cauchy Schwarz} gives
\begin{equation*}
|\langle b\tau_D u,\tau_D v\rangle_{L^2(\partial\Omega)}| \le 2^{\frac{n}{2}}\|b\|_{L^\infty(\partial \Omega)}\|\tau_D\|^2\|u\|_{H^1}\|v\|_{H^1},
\end{equation*}
and, as in Lemma~\ref{lem:basic Dirichlet}(iii) with $C_S$ replaced by $\widetilde{C}_S$,
\begin{equation*}
|q_s^R(u,v)| \le 2^{\frac{n}{2}}(M_\mathcal{K}^2+2|s_0|M_\mathcal{K}+\widetilde{C}_{S}M_\mathcal{K}'+|s|^2+\|b\|_{L^\infty(\partial \Omega)}\|\tau_D\|^2)\|u\|_{H^1}\|v\|_{H^1},
\end{equation*}
which proves the boundedness of $q_s^R$.

If $b$ takes negative values, the boundary term has negative sign, hence we find
\begin{align}\notag
\operatorname{Sc}\langle b\tau_D u,\tau_D u\rangle_{L^2(\partial\Omega)}&=\int_{\partial \Omega} b |\tau_D u|^2\,d\sigma \ge \int_{\partial \Omega} \min\{b,0\} |\tau_D u|^2\,d\sigma\\ \label{eq:inequality boundary term}
&\ge -\|\min\{b,0\}\|_{L^\infty(\partial \Omega)}\|\tau_D\|^2\|u\|^2_{H^1}.
\end{align}

Let $u\in H^1(\Omega)$, $X:=\|u\|_D$ and $Y:=\|u\|_{L^2}$, so that $\|u\|_{H^1}^2=X^2+Y^2$. Arguing as in Lemma~\ref{lem:basic Dirichlet}(iv), collecting the contributions \eqref{eq:bound Zieiv neumann} and \eqref{eq:inequality boundary term} in $G_{\mathcal{K},b}$,  we get
\begin{align}\notag
\operatorname{Sc} q_s^R(u,u) &\ge m_{\mathcal{K}}X^2-2|s_0|M_{\mathcal{K}}XY+|s|^2Y^2-\widetilde{C}_SM'_{\mathcal{K}}(X^2+Y^2)\\ \notag
&\quad-\|\min\{b,0\}\|_{L^\infty(\partial \Omega)}\|\tau_D\|^2(X^2+Y^2)\\ \label{eq:inequality Sc q_s R}
&=(m_\mathcal{K}-G_{\mathcal{K},b})X^2-2|s_0|M_\mathcal{K}XY+(|s|^2-G_{\mathcal{K},b})Y^2.
\end{align}
Set
\[
A:=m_\mathcal{K}-G_{\mathcal{K},b},\qquad B:=|s_0|M_\mathcal{K},\qquad C:=|s|^2-G_{\mathcal{K},b}.
\]
then $A>0$ by assumption, and $AC-B^2=d_s>0$ is equivalent to \eqref{eq:bisectorial condition robin}. This means that we can apply  Lemma~\ref{lem_Quadratic_form}, where the constant in \eqref{Eq_Quadratic_form_3} is
\[
\lambda_s=\frac{1}{2}\Big(|s|^2+m_\mathcal{K}-2G_{\mathcal{K},b}
-\sqrt{(|s|^2-m_\mathcal{K})^2+4s_0^2M_\mathcal{K}^2}\Big)>0,
\]
since $A-C=m_\mathcal{K}-|s|^2$, and \eqref{eq:inequality Sc q_s R} and \eqref{Eq_Quadratic_form_3} give \[\operatorname{Sc}q_s^R(u,u)\geq\lambda_s\|u\|_{H^1}^2.\]
Hence $\operatorname{Sc}q_s^R$ is coercive and, since $|\langle f,v\rangle_{L^2}|\leq2^{\frac{n}{2}}\|f\|_{L^2}\|v\|_{H^1}$, the Lax-Milgram lemma \cite[Lemma~2.2]{ColomboMantovaniSchlosser2024Gradient} gives a unique $u_f\in H^1(\Omega)$ satisfying \eqref{eq:weak solution q_S^R}.
Choosing $v=u_f$ in \eqref{eq:weak solution q_S^R} and taking scalar parts, we get
\[
Q(X,Y)\leq\operatorname{Sc}q_s^R(u_f,u_f)=\operatorname{Sc}\langle f,u_f\rangle_{L^2}\leq\|f\|_{L^2}\,Y,
\]
with $X=\|u_f\|_D$ and $Y=\|u_f\|_{L^2}$. Then we can apply Lemma~\ref{lem_apriori} with $F=\|f\|_{L^2}$, which gives \eqref{eq:robin estimates L2 D} and \eqref{eq:robin estimate H1}.
\end{proof}

In Theorem~\ref{thm:weak resolvent robin case} we do not obtain, in general, a double sector as in Theorem~\ref{thm:bisectoriality estimates}, because the term $G_{\mathcal{K},b}$ in \eqref{eq:bisectorial condition robin} determines a gap around the origin.
Writing $s=x+Jy$ as in Remark~\ref{rem:pictures}, condition \eqref{eq:bisectorial condition robin} becomes
\[
y^2>\Big(\frac{M_\mathcal{K}^2}{m_\mathcal{K}-G_{\mathcal{K},b}}-1\Big)x^2+G_{\mathcal{K},b},
\]
so that the boundary of the solvability region is a hyperbola which crosses the imaginary axis at $|y|=\sqrt{G_{\mathcal{K},b}}$ and whose asymptotes are the lines $|y|=\tan(\omega_{\mathcal{K},b})|x|$, with \[\omega_{\mathcal{K},b}:=\arctan\sqrt{\frac{M_\mathcal{K}^2}{m_\mathcal{K}-G_{\mathcal{K},b}}-1}.\]
Note that by Remark~\ref{rem:alpha bigger than one} we still have
\[\frac{M_\mathcal{K}^2}{m_\mathcal{K}-G_{\mathcal{K},b}}\geq\frac{M_\mathcal{K}^2}{m_\mathcal{K}}\geq n>1.\]

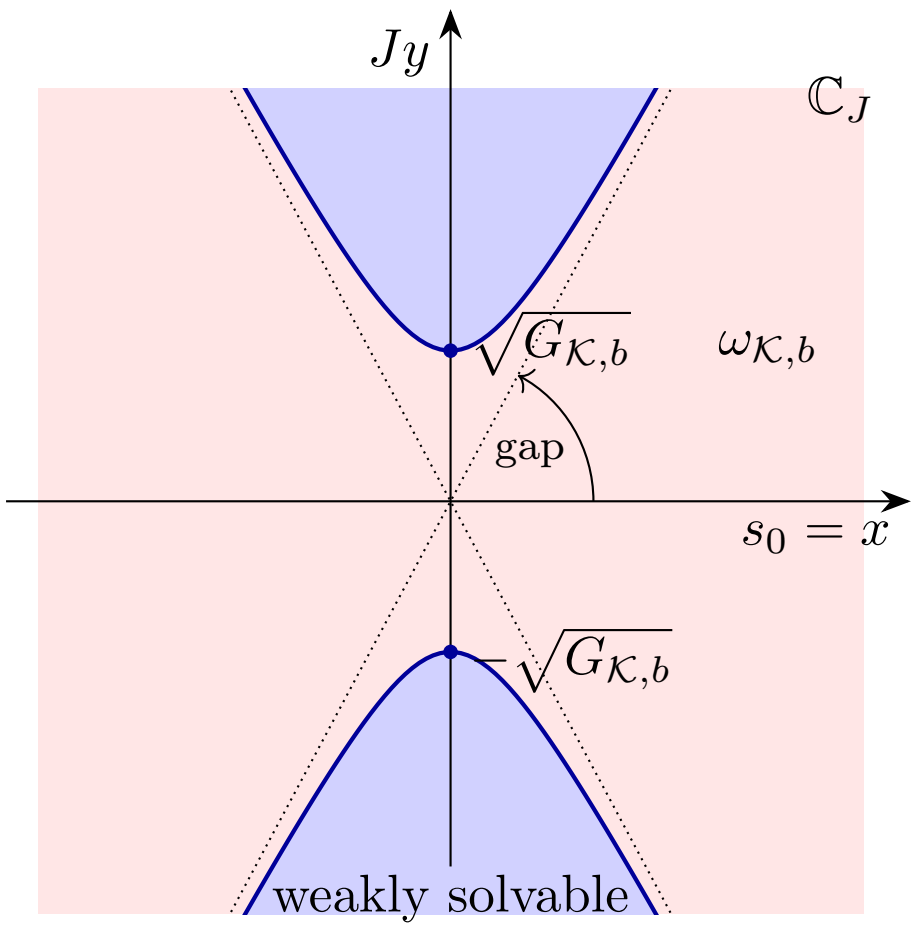
\begin{figure}[ht]
\centering
\begin{tikzpicture}[scale=1.05]
\begin{scope}
\clip (-2.6,-2.6) rectangle (2.6,2.6);
\fill[red!10] (-2.6,-2.6) rectangle (2.6,2.6);
\fill[blue!18] plot[domain=-2.6:2.6,samples=120] (\x,{sqrt(3.5*\x*\x+0.9)}) -- (2.6,3) -- (-2.6,3) -- cycle;
\fill[blue!18] plot[domain=-2.6:2.6,samples=120] (\x,{-sqrt(3.5*\x*\x+0.9)}) -- (2.6,-3) -- (-2.6,-3) -- cycle;
\draw[thick,blue!60!black] plot[domain=-2.6:2.6,samples=120] (\x,{sqrt(3.5*\x*\x+0.9)});
\draw[thick,blue!60!black] plot[domain=-2.6:2.6,samples=120] (\x,{-sqrt(3.5*\x*\x+0.9)});
\draw[densely dotted] (61.87:5) -- (241.87:5);
\draw[densely dotted] (-61.87:5) -- (118.13:5);
\end{scope}
\draw[-{Stealth[length=2mm]},thin] (-2.8,0) -- (2.9,0) node[below left] {\small $s_0=x$};
\draw[-{Stealth[length=2mm]},thin] (0,-2.3) -- (0,3.1) node[below left] {\small $Jy$};
\node[anchor=north east] at (2.8,2.8) {\small $\mathbb{C}_J$};
\fill[blue!60!black] (0,0.9487) circle (1.3pt) (0,-0.9487) circle (1.3pt);
\node[anchor=west,inner sep=1pt] at (0.08,0.9987) {\small $\sqrt{G_{\mathcal{K},b}}$};
\node[anchor=west,inner sep=1pt] at (0.08,-0.9987) {\small $-\sqrt{G_{\mathcal{K},b}}$};
\draw[->] (0.9,0) arc (0:61.87:0.9);
\node at (2.0,0.95) {\small $\omega_{\mathcal{K},b}$};
\node[inner sep=1.5pt] at (0,-2.5) {\small weakly solvable};
\node at (0.5,0.3) {\scriptsize gap};
\end{tikzpicture}
\caption{Robin-type boundary conditions, Theorem~\ref{thm:weak resolvent robin case}: the solvability region (blue) is bounded by the hyperbola $y^2=\big(\frac{M_\mathcal{K}^2}{m_\mathcal{K}-G_{\mathcal{K},b}}-1\big)x^2+G_{\mathcal{K},b}$. Compared with Figure~\ref{fig:dirichlet}, a neighbourhood of the origin of size $\sqrt{G_{\mathcal{K},b}}$ along the imaginary axis is excluded; far from the origin the region approaches the complement of the double sector bounded by the dotted asymptotes.}
\label{fig:robin}
\end{figure}

In the next corollary we state the case where the gap disappears, which, by \eqref{eq:gap G kb}, happens if $b \ge 0$ and the matrix $\mathcal{K}$ is constant.
In this case \eqref{eq:Kij is L-infinity}, \eqref{eq:partial derivatives Kij are L^n} and \eqref{eq:partial derivatives Kij are L^n 2} are trivially satisfied, while \eqref{eq:m_K constant} becomes equivalent to the invertibility of $\mathcal{K}$.

\begin{corollary}\label{cor:robin constant} Let $\mathcal{K}$ be an invertible constant matrix and let $b \in L^\infty(\partial\Omega)$ be such that $b \ge 0$. Let $s \in \mathbb{R}^{n+1}$ be such that
\begin{equation}
\label{eq:bisectorial condition robin special case}
|s| > \frac{M_{\mathcal{K}}}{\sqrt{m_{\mathcal{K}}}}|s_0|.
\end{equation}
Then for every $f \in L^2(\Omega)$ there exists a unique $u_f \in H^1(\Omega)$ satisfying \eqref{eq:weak solution q_S^R}, and
\begin{equation}
\label{eq:estimates L2 D norm robin}
\|u_f\|_{L^2} \le \frac{\|f\|_{L^2}}{|s|^2-\frac{s_0^2M_{\mathcal{K}}^2}{m_{\mathcal{K}}}}
\quad \text{and}\quad
\|u_f\|_{D} \le \frac{|s|\,\|f\|_{L^2}}{\sqrt{m_{\mathcal{K}}}\left(|s|^2-\frac{s_0^2M_{\mathcal{K}}^2}{m_\mathcal{K}}\right)}.
\end{equation}
\end{corollary}

\begin{proof}
The assumptions give $M'_\mathcal{K}=0$ and $\min\{b,0\}=0$, hence $G_{\mathcal{K},b}=0$, and \eqref{eq:bisectorial condition robin} reduces to \eqref{eq:bisectorial condition robin special case}. Theorem~\ref{thm:weak resolvent robin case} applies with $d_s=m_\mathcal{K}|s|^2-s_0^2M_\mathcal{K}^2$, and \eqref{eq:robin estimates L2 D} becomes
\[
\|u_f\|_{L^2}\leq\frac{m_\mathcal{K}\|f\|_{L^2}}{m_\mathcal{K}|s|^2-s_0^2M_\mathcal{K}^2},\qquad\|u_f\|_D\leq\frac{\sqrt{m_\mathcal{K}}\,|s|\,\|f\|_{L^2}}{m_\mathcal{K}|s|^2-s_0^2M_\mathcal{K}^2},
\]
which is \eqref{eq:estimates L2 D norm robin}.
\end{proof}

\section{The case \texorpdfstring{$\Omega=\mathbb{R}^n$}{Omega = Rn}}\label{sec:Rn}
In this section we restrict to the case $\Omega = \mathbb{R}^n$ and consider the operator $T$ with domain
\begin{equation*}
\operatorname{dom}(T)= H^1(\mathbb{R}^n).
\end{equation*}
Since $H^1(\mathbb{R}^n) = H^1_0(\mathbb{R}^n)$ (see \cite[Corollary~3.23]{AdamsFournier2003}), the invertibility of $Q_s[T]$ can be studied with the results of Section~\ref{sec:dirichlet}. Moreover, for every $u\in H^1(\mathbb{R}^n)$, by the triangle inequality, Lemma~\ref{lem:Clifford norms}(ii) and the Cauchy--Schwarz inequality,
\begin{equation}\label{eq:T bounded}
\begin{split}
\|Tu\|_{L^2} &\le \sum_{i=1}^n \Big\|\sum_{j=1}^n K_{ij}\partial_{x_j}u\Big\|_{L^2}\le \sum_{i=1}^n \sum_{j=1}^n \|K_{ij}\|_\infty \Big\|\partial_{x_j}u\Big\|_{L^2}\\
&\le \sum_{i=1}^n \Big(\sum_{j=1}^n \|K_{ij}\|_\infty^2\Big)^{\frac{1}{2}}\|u\|_{D}= M_{\mathcal{K}}\|u\|_D,
\end{split}
\end{equation}
which in particular shows that $T:H^1(\mathbb{R}^n)\to L^2(\mathbb{R}^n)$ is bounded.

To prove regularity of weak solutions we use the difference quotient operator which, for every $h \in \mathbb{R}^n\setminus\{0\}$, is defined by
\begin{equation}\label{Eq_Delta_h}
\Delta_h : L^2(\mathbb{R}^n) \longrightarrow L^2(\mathbb{R}^n),\qquad
\Delta_h u:= \frac{1}{|h|}(\tau_hu-u),
\end{equation}
where $\tau_h u(x):=u(x+h)$ is the translation by $h$. The operators $\Delta_h$ and $\tau_h$ act componentwise on vector- and matrix-valued functions.

\begin{lemma}\label{lem:Delta properties}
Let $h\in\mathbb{R}^n\setminus\{0\}$. Then the difference quotient operator $\Delta_h$ from \eqref{Eq_Delta_h} satisfies the following properties.
\begin{enumerate}[label*=\emph{(\roman*)}]
\item $\Delta_h\in\mathcal{B}(L^2(\mathbb{R}^n))$ with $\Vert\Delta_h\Vert\leq\frac{2}{|h|}$.
\item Its adjoint with respect to $\langle\cdot,\cdot\rangle_{L^2}$ is $\Delta_{-h}$, that is
\begin{equation}
\label{Eq_Delta_h_adjoint}
\langle\Delta_hu,v\rangle_{L^2}=\langle u,\Delta_{-h}v\rangle_{L^2},\qquad u,v\in L^2(\mathbb{R}^n).
\end{equation}
\item For every $u\in L^\infty(\mathbb{R}^n)$ and $v\in L^2(\mathbb{R}^n)$ the following product rule holds
\begin{equation}
\label{Eq_Delta_h_product_rule}
\Delta_h(uv)=\tau_h u\,\Delta_hv+\Delta_hu\,v.
\end{equation}
\item For every $u\in H^1(\mathbb{R}^n)$ also $\Delta_h u\in H^1(\mathbb{R}^n)$, with
\[\partial_{x_i}\Delta_hu=\Delta_h\partial_{x_i}u, \quad i\in\{1,\dots,n\}.\]
\item For every $u\in H^1(\mathbb{R}^n)$ it holds
\begin{equation}\label{Eq_Delta_L2_estimate}
\Vert\Delta_hu\Vert_{L^2}\leq\Vert u\Vert_{D}.
\end{equation}
\item Let $u\in C^1(\mathbb{R}^n)$ have bounded derivatives. Then
\begin{equation}\label{Eq_Delta_Linfty_estimate}
\Vert\Delta_hu\Vert_\infty \le \|\underline{\nabla}u\|_{\mathcal{L}^\infty}:=\sup_{x\in\mathbb{R}^n}\Big(\sum_{i=1}^n\Big|\partial_{x_i}u(x)\Big|^2\Big)^{\frac{1}{2}}.
\end{equation}
\end{enumerate}
\end{lemma}

\begin{proof}
 Statements (i) and (iii) are immediate consequences of the definition (see also \cite[Lemma~7.23 and Section~7.11]{GilbargTrudinger2001Elliptic}), and (iv) easily follows from the definition of weak derivatives. The change of variables $y=x+h$ gives
\[
\langle\Delta_hu,v\rangle_{L^2}=\int_{\mathbb{R}^n}\frac{\overline{u(x+h)}-\overline{u(x)}}{|h|}v(x)\,dx=\int_{\mathbb{R}^n}\overline{u(y)}\frac{v(y-h)-v(y)}{|-
h|}\,dy=\langle u,\Delta_{-h}v\rangle_{L^2},
\]
which proves (ii). To prove (v), for smooth functions $u$ we have
\[
u(x+h)-u(x)=\int_0^1\sum_{i=1}^nh_i\partial_{x_i}u(x+th)\,dt,
\]
then using the following inequality which holds pointwise
\[\left|\sum_{i=1}^nh_i\partial_{x_i}u\right|\leq|h|\left(\sum_{i=1}^n|\partial_{x_i}u|^2\right)^{1/2}\]
and Minkowski's integral inequality gives \eqref{Eq_Delta_L2_estimate} for smooth functions, then we can extend it to all $H^1(\mathbb{R}^n)$ by density and find (v). Finally, (vi) follows from the same representation formula.
\end{proof}

\begin{lemma}\label{lem_Delta_H1}
Let $u\in L^2(\mathbb{R}^n)$ be such that, for some $r>0$,
\begin{equation*}
\sup\limits_{0<|h|<r}\Vert\Delta_hu\Vert_{L^2}=:\kappa<\infty.
\end{equation*}
Then $u\in H^1(\mathbb{R}^n)$ and
\[\left\Vert\partial_{x_i}u\right\Vert_{L^2}\leq \kappa\text{ for every }i\in\{1,\dots,n\}.\]
\end{lemma}

\begin{proof}
We extend \cite[Lemma~7.24]{GilbargTrudinger2001Elliptic} to Clifford valued functions (see also \cite[Section~5.8.2, Theorem~3(ii)]{Evans2010}). Let $i\in\{1,\dots,n\}$ and $n_i=(0,\dots,1,\dots,0)$ the corresponding unit vector in $\mathbb{R}^n$. Then in particular
\begin{equation*}
\sup\limits_{t\in(0,r)}\Vert\Delta_{tn_i}u\Vert_{L^2}<\infty.
\end{equation*}
Since this family of vectors $\{\Delta_{tn_i}u\}_{t\in(0,r)}$ is bounded, there exists a sequence $\{t_k\}_k\in(0,r)$ with $\lim_{k\rightarrow\infty}t_k=0$, and a function $v\in L^2(\mathbb{R}^n)$, such that
\begin{equation*}
\lim\limits_{k\rightarrow\infty}\Delta_{t_kn_i}u=v_i\qquad\text{weakly in }L^2(\mathbb{R}^n).
\end{equation*}
This means that for every test function $\varphi\in C_c^\infty(\mathbb{R}^n)$ the following convergence holds
\begin{equation*}
\langle v_i,\varphi\rangle_{L^2}=\lim\limits_{k\rightarrow\infty}\langle\Delta_{t_kn_i}u,\varphi\rangle_{L^2}=-\lim\limits_{k\rightarrow\infty}\langle u,\Delta_{-t_kn_i}\varphi\rangle_{L^2}=-\lim\limits_{k\rightarrow\infty}\int_{\mathbb{R}^n}\overline{u(x)}\Delta_{-t_kn_i}\varphi(x)dx.
\end{equation*}
Using now the $k$-independent upper bound
\begin{equation*}
|\Delta_{-t_kn_i}\varphi(x)|\leq\begin{cases} \sup_{y \in \mathbb{R}^n}\left(\sum_{i=1}^n|\partial_{x_i}\varphi (y)|^2\right)^{1/2}, & x\in\operatorname{supp}(\varphi)+U_r(0), \\ 0, & x\notin\operatorname{supp}(\varphi)+U_r(0), \end{cases}
\end{equation*}
we can use the dominated convergence theorem to carry the limit inside the integral
\begin{equation*}
\langle v_i,\varphi\rangle_{L^2}=-\int_{\mathbb{R}^n}\overline{u(x)}\lim\limits_{k\rightarrow\infty}\Delta_{-t_kn_i}\varphi(x)dx=-\int_{\mathbb{R}^n}\overline{u(x)}\partial_{x_i}\varphi(x)dx.
\end{equation*}
This proves that $u$ is partially differentiable with respect to $x_i$, with partial derivative $\partial_{x_i}u=v_i\in L^2(\mathbb{R}^n)$. Moreover, the norm of the derivative can be estimated by
\begin{equation*}
\Big\Vert\partial_{x_i}u\Big\Vert_{L^2}=\Vert v_i\Vert_{L^2}\leq\liminf\limits_{k\rightarrow\infty}\Vert\Delta_{-t_kn_i}u\Vert_{L^2}\leq \kappa. \qedhere
\end{equation*}
\end{proof}

\begin{theorem}\label{thm:regularity}
Assume that
\begin{equation}
\label{eq:derivatives K are Linfinity}
\partial_{x_k}K_{ij} \in L^\infty(\mathbb{R}^n),\quad i,j,k \in \{1,\dots,n\}.
\end{equation}
Let $f \in L^2(\mathbb{R}^n)$ and $s \in \mathbb{R}^{n+1}$. If $u \in H^1(\mathbb{R}^n)$ is such that
\begin{equation}
\label{eq:weak solution on R^n}
q_s^D(u,v) = \langle f,v\rangle_{L^2}, \quad\text{for all }v \in H^1(\mathbb{R}^n),
\end{equation}
then $u\in H^2(\mathbb{R}^n)$ and
\begin{equation}
\label{eq:u is strong solution}
Q_s[T]u=f.
\end{equation}
\end{theorem}

\begin{proof}
Note that \eqref{eq:Kij is L-infinity} and \eqref{eq:derivatives K are Linfinity} give $Z_{im}\in L^\infty(\mathbb{R}^n)$. We show that
\begin{equation}
\label{eq;L^2-norm inequality for delta_h partial_i u}
\sup_{h \in \mathbb{R}^{n}\setminus\{0\}} \left\|\Delta_h \partial_{x_i}u\right\|_{L^2} < \infty, \quad i \in \{1,\dots,n\};
\end{equation}
then Lemma~\ref{lem_Delta_H1} implies $\partial_{x_i}u \in H^1(\mathbb{R}^n)$ for every $i$, i.e. $u \in H^2(\mathbb{R}^n)$.

Let $v \in H^1(\mathbb{R}^n)$, testing \eqref{eq:weak solution on R^n} with $\Delta_{-h} v\in H^1(\mathbb{R}^n)$, since $\mathcal{K}^\intercal\mathcal{K}$ is real and symmetric, and by \eqref{eq:Clifford Cauchy Schwarz}
\begin{align*}
    &\langle\partial_{x_m}u,(2s_0K_{im}-Z_{im})e_iw\rangle_{L^2}= \langle \overline{(2s_0K_{im}-Z_{im})e_i}\partial_{x_m}u,w\rangle_{L^2}\\
    &=\langle \overline{e_i}\,(2s_0K_{im}-\overline{Z_{im}})\partial_{x_m}u,w\rangle_{L^2}=-\langle e_i(2s_0K_{im}+Z_{im})\partial_{x_m}u,w\rangle_{L^2},
\end{align*}
we find
\begin{equation}
\label{eq:regularity theorem 1}
\left\langle \mathcal{K}^\intercal\mathcal{K}\underline{\nabla}u,\underline{\nabla}(\Delta_{-h}v)\right\rangle_{\mathcal{L}^2} = \langle \Phi,\Delta_{-h}v\rangle_{L^2},\qquad
\Phi := f-|s|^2 u + \sum_{i=1}^n\sum_{m=1}^n e_i (2s_0 K_{im}+Z_{im})\partial_{x_m} u.
\end{equation}
By Lemma~\ref{lem:Delta properties}(iv), \eqref{Eq_Delta_h_adjoint} and \eqref{Eq_Delta_h_product_rule}, the left-hand side of \eqref{eq:regularity theorem 1} equals
\begin{align}\notag
\left\langle \mathcal{K}^\intercal\mathcal{K}\underline{\nabla}u,\Delta_{-h}(\underline{\nabla}v)\right\rangle_{\mathcal{L}^2} &= \langle\Delta_{h}(\mathcal{K}^\intercal\mathcal{K}\underline{\nabla}u),\underline{\nabla}v\rangle_{\mathcal{L}^2}\\ \label{eq:regularity theorem 2}
&=\langle\tau_h(\mathcal{K}^\intercal\mathcal{K})\Delta_h(\underline{\nabla}u),\underline{\nabla}v\rangle_{\mathcal{L}^2}+\langle\Delta_h (\mathcal{K}^\intercal\mathcal{K})\underline{\nabla} u,\underline{\nabla}v\rangle_{\mathcal{L}^2}.
\end{align}
In \eqref{eq:regularity theorem 2} the first term contains the difference quotients of $\underline{\nabla}u$, which we want to estimate, while in the second term the difference quotient acts on the coefficients. Combining \eqref{eq:regularity theorem 1} and \eqref{eq:regularity theorem 2}, taking scalar parts and using \eqref{eq:Clifford Cauchy Schwarz}, we find
\begin{equation}\label{eq:regularity theorem 3}
\left|\operatorname{Sc} \left\langle \tau_h(\mathcal{K}^\intercal \mathcal{K})\Delta_h(\underline{\nabla}u),\underline{\nabla}v\right\rangle_{\mathcal{L}^2}\right|
\le\|\Phi\|_{L^2}\|\Delta_{-h}v\|_{L^2}+\left\|\Delta_h(\mathcal{K}^\intercal\mathcal{K})\underline{\nabla}u\right\|_{\mathcal{L}^2}\|\underline{\nabla}v\|_{\mathcal{L}^2}.
\end{equation}
Since $e_i$ and $2s_0K_{im}+Z_{im}$ are paravectors, Lemma~\ref{lem:Clifford norms}(ii) gives
\[|e_i(2s_0K_{im}+Z_{im})|\leq2|s_0||K_{im}|+|Z_{im}|.\]
Hence, with
\[
C:=\max_{m\in\{1,\dots,n\}}\sum_{i=1}^n \big(2|s_0|\|K_{im}\|_{L^\infty}+\|Z_{im}\|_{L^\infty}\big)<\infty,
\]
the triangle and the Cauchy-Schwarz inequalities give
\begin{equation}\label{eq:regularity theorem 6}
\|\Phi\|_{L^2} \le \|f\|_{L^2}+|s|^2\|u\|_{L^2}+C\sum_{m=1}^n\left\|\partial_{x_m}u\right\|_{L^2}\le\|f\|_{L^2}+|s|^2\|u\|_{L^2}+\sqrt{n}\,C\|u\|_D.
\end{equation}
The entries of $\mathcal{K}^\intercal\mathcal{K}$ belong to $C^1(\mathbb{R}^n)$ and have bounded derivatives by \eqref{eq:Kij is L-infinity} and \eqref{eq:derivatives K are Linfinity}, then by \eqref{Eq_Delta_Linfty_estimate}, \[\|\Delta_h(\mathcal{K}^\intercal\mathcal{K})_{lm}\|_\infty\leq\|\underline{\nabla}(\mathcal{K}^\intercal\mathcal{K})_{lm}\|_{\mathcal{L}^\infty}.\] Hence, by the triangle and the Cauchy--Schwarz inequalities, with the constant
\[
C':=\Big(\sum_{l,m=1}^n\|\underline{\nabla}(\mathcal{K}^\intercal\mathcal{K})_{lm}\|_{\mathcal{L}^\infty}^2\Big)^{\frac{1}{2}},
\]
which is independent of $h$, we have
\begin{equation}
\label{eq:regularity theorem 7}
\left\|\Delta_h(\mathcal{K}^\intercal\mathcal{K})\underline{\nabla}u\right\|_{\mathcal{L}^2} \le C'\|u\|_D.
\end{equation}
Plugging \eqref{eq:regularity theorem 6} and \eqref{eq:regularity theorem 7} into \eqref{eq:regularity theorem 3} and using \eqref{Eq_Delta_L2_estimate} for $\Delta_{-h}v$, we get
\begin{equation*}
\left|\operatorname{Sc} \left\langle \tau_h(\mathcal{K}^\intercal \mathcal{K})\Delta_h(\underline{\nabla}u),\underline{\nabla}v\right\rangle_{\mathcal{L}^2}\right| \le \big(\|f\|_{L^2}+|s|^2 \|u\|_{L^2}+C''\|u\|_D\big)\|v\|_D,
\end{equation*}
where
$$
\qquad C'':=\sqrt{n}\,C+C'.
$$
Now we choose $v = \Delta_h u$, so that $\underline{\nabla}v=\Delta_h\underline{\nabla}u$ by Lemma~\ref{lem:Delta properties}(iv). Since
$$
\tau_h(\mathcal{K}^\intercal\mathcal{K})(x)=\mathcal{K}^\intercal\mathcal{K}(x+h),
$$
 the lower bound \eqref{eq:lower bound m_k l2 product} also holds for the translated matrix, and we obtain
\begin{equation*}
m_{\mathcal{K}}\|\Delta_h u\|^2_D \le \big(\|f\|_{L^2}+|s|^2 \|u\|_{L^2}+C''\|u\|_D\big)\|\Delta_h u\|_D.
\end{equation*}
We finally get
\[
\Big\|\Delta_h\partial_{x_i}u\Big\|_{L^2}\leq\|\Delta_hu\|_D\leq\frac{1}{m_\mathcal{K}}\big(\|f\|_{L^2}+|s|^2\|u\|_{L^2}+C''\|u\|_D\big),\quad i\in\{1,\dots,n\},
\]
which proves \eqref{eq;L^2-norm inequality for delta_h partial_i u}, and hence $u\in H^2(\mathbb{R}^n)$.

It remains to prove \eqref{eq:u is strong solution}. Since $u\in H^2(\mathbb{R}^n)$ and $K_{ij},\partial_{x_k}K_{ij}\in L^\infty(\mathbb{R}^n)$, we have $Tu\in H^1(\mathbb{R}^n)$, i.e. $u\in\operatorname{dom}(T^2)$, in particular $Q_s[T]u\in L^2(\mathbb{R}^n)$. The computation of Section~\ref{sec:weak}, performed with $\Omega=\mathbb{R}^n$ (first for $v\in C_c^\infty(\mathbb{R}^n)$, where no boundary term appears, and then for $v\in H^1(\mathbb{R}^n)$ by density), gives
\[
\langle Q_s[T]u,v\rangle_{L^2}=q_s^D(u,v)=\langle f,v\rangle_{L^2}
\]
for every $v\in H^1(\mathbb{R}^n)$. Hence, taking the scalar part, $Q_s[T]u-f$ is orthogonal to $H^1(\mathbb{R}^n)$ and so it must be zero, i.e. $Q_s[T]u=f$.
\end{proof}

By combining Theorem~\ref{thm:regularity} with Theorem~\ref{thm:bisectoriality estimates}, if $s \in \mathbb{R}^{n+1}$ satisfies \eqref{eq:inequality bisector s}, then for every $f \in L^2(\mathbb{R}^n)$ there exists a solution $u_f \in H^2(\mathbb{R}^n)\subseteq\operatorname{dom}(T^2)$ which satisfies $Q_s[T]u_f = f$. To conclude that $s \in \rho_S(T)$ we also need uniqueness in $\operatorname{dom}(T^2)$, which follows from the next corollary.

\begin{corollary}\label{cor:domain T2}
Assume \eqref{eq:derivatives K are Linfinity}. Then
\begin{equation}
\label{eq:domain T2}
\operatorname{dom}(T^2)=H^2(\mathbb{R}^n).
\end{equation}
\end{corollary}
\begin{proof}
Since $K_{ij},\partial_{x_k}K_{ij}\in L^\infty(\mathbb{R}^n)$, for every $w\in H^2(\mathbb{R}^n)$ we have $Tw\in H^1(\mathbb{R}^n)$; hence $$H^2(\mathbb{R}^n)\subseteq\operatorname{dom}(T^2). $$
For the opposite inclusion we first establish an integration by parts formula. Set
\[
b_i:=\sum_{j=1}^n\partial_{x_j}K_{ij}\in L^\infty(\mathbb{R}^n),\qquad T^\sharp v:=\sum_{i=1}^ne_i\sum_{j=1}^n\partial_{x_j}(K_{ij}v)=Tv+\sum_{i=1}^ne_ib_iv,\qquad v\in H^1(\mathbb{R}^n).
\]
For $w\in H^1(\mathbb{R}^n)$ and $v\in C_c^\infty(\mathbb{R}^n)$, using \eqref{eq:Clifford Cauchy Schwarz}, $\overline{e_i}=-e_i$ and an integration by parts, we get
\[
\begin{split}
\langle Tw,v\rangle_{L^2}&=\sum_{i,j=1}^n\Big\langle\partial_{x_j}w,K_{ij}\overline{e_i}v\Big\rangle_{L^2}=-\sum_{i,j=1}^n\Big\langle\partial_{x_j}w,e_iK_{ij}v\Big\rangle_{L^2}\\
&=\sum_{i,j=1}^n\Big\langle w,e_i\partial_{x_j}(K_{ij}v)\Big\rangle_{L^2}=\langle w,T^\sharp v\rangle_{L^2},
\end{split}
\]
and, by density of $C_c^\infty(\mathbb{R}^n)$ in $H^1(\mathbb{R}^n)$,
\begin{equation}\label{eq:formal adjoint}
\langle Tw,v\rangle_{L^2}=\langle w,T^\sharp v\rangle_{L^2},\qquad w,v\in H^1(\mathbb{R}^n).
\end{equation}
Now let $u\in\operatorname{dom}(T^2)$, i.e. $u\in H^1(\mathbb{R}^n)$ and $Tu\in H^1(\mathbb{R}^n)$, and fix $v\in C_c^\infty(\mathbb{R}^n)$. By \eqref{eq:formal adjoint} with $w=Tu$ we have
\[\langle T^2u,v\rangle_{L^2}=\langle Tu,T^\sharp v\rangle_{L^2}.\] The two maps
\[H^1(\mathbb{R}^n)\ni w\mapsto\langle Tw,T^\sharp v\rangle_{L^2}\quad\text{and}\quad H^1(\mathbb{R}^n)\ni w\mapsto q_0^D(w,v)\]
are continuous by \eqref{eq:T bounded} and by Lemma~\ref{lem:basic Dirichlet}(iii), respectively, and they coincide on $C_c^\infty(\mathbb{R}^n)$, since for $w\in C_c^\infty(\mathbb{R}^n)$ both are equal to $\langle T^2w,v\rangle_{L^2}$, by \eqref{eq:formal adjoint} and by the computation of Section~\ref{sec:weak} with $\Omega=\mathbb{R}^n$, respectively. Hence they coincide on $H^1(\mathbb{R}^n)$, and in particular
\[
q_0^D(u,v)=\langle T^2u,v\rangle_{L^2},\qquad v\in C_c^\infty(\mathbb{R}^n).
\]
Since $T^2u\in L^2(\mathbb{R}^n)$, both sides are continuous in $v$ with respect to the $H^1$-norm, so the identity extends to every $v\in H^1(\mathbb{R}^n)$. Thus $u$ satisfies \eqref{eq:weak solution on R^n} with $s=0$ and $f=T^2u$, and Theorem~\ref{thm:regularity} gives $u\in H^2(\mathbb{R}^n)$.
\end{proof}

We can now show that $T$ is a closed operator when equipped with $\operatorname{dom}(T) = H^1(\mathbb{R}^n)$.

\begin{lemma}\label{lem:T closed}
Let $m_\mathcal{K}>C_SM'_\mathcal{K}$ and assume \eqref{eq:derivatives K are Linfinity}. Then there exists $c>0$ such that
\begin{equation}\label{eq:graph norm}
\|u\|_D^2\leq c\big(\|Tu\|_{L^2}^2+\|u\|_{L^2}^2\big),\qquad u\in H^1(\mathbb{R}^n).
\end{equation}
In particular, $T$ with $\operatorname{dom}(T)=H^1(\mathbb{R}^n)$ is a closed operator.
\end{lemma}

\begin{proof}
Estimate \eqref{eq:graph norm} states that the graph norm of $T$ is equivalent to the $H^1$-norm. Let $u\in H^2(\mathbb{R}^n)$, so that $Tu\in H^1(\mathbb{R}^n)$. By \eqref{eq:formal adjoint} with $w=u$ and $v=Tu$ we get
$$\langle Tu,Tu\rangle_{L^2}=\langle u,T^2u\rangle_{L^2}+\langle u,\sum_{i=1}^ne_ib_iTu\rangle_{L^2}.
$$
We take scalar parts and use
$$\operatorname{Sc}\langle u,T^2u\rangle_{L^2}=\operatorname{Sc}\langle T^2u,u\rangle_{L^2}=\operatorname{Sc}q_0^D(u,u),$$
by the last part of the proof of Theorem~\ref{thm:regularity},
the lower bound \eqref{eq:lower bound Dirichlet} with $s=0$, i.e. \[\operatorname{Sc}q_0^D(u,u)\geq c_\mathcal{K}\|u\|_D^2,\] and
\[\big|\operatorname{Sc}\langle u,\sum_{i=1}^n e_ib_iTu\rangle_{L^2}\big|\leq\beta\|u\|_{L^2}\|Tu\|_{L^2},\text{ with } \beta:=\sum_{i=1}^n\|b_i\|_\infty.\]
Hence we obtain
\[
c_\mathcal{K}\|u\|_D^2\leq\|Tu\|_{L^2}^2+\beta\|u\|_{L^2}\|Tu\|_{L^2}\leq\Big(1+\frac{\beta}{2}\Big)\|Tu\|_{L^2}^2+\frac{\beta}{2}\|u\|_{L^2}^2.
\]
This is \eqref{eq:graph norm} for $u\in H^2(\mathbb{R}^n)$, with $c:=\frac{2+\beta}{2c_\mathcal{K}}$. Since $H^2(\mathbb{R}^n)$ is dense in $H^1(\mathbb{R}^n)$ and both sides of \eqref{eq:graph norm} are continuous with respect to the $H^1$-norm by \eqref{eq:T bounded}, \eqref{eq:graph norm} holds on $H^1(\mathbb{R}^n)$. Now let $u_k\in H^1(\mathbb{R}^n)$ with $u_k\to u$ and $Tu_k\to w$ in $L^2(\mathbb{R}^n)$, by \eqref{eq:graph norm}, $\{u_k\}$ is a Cauchy sequence in $H^1(\mathbb{R}^n)$, hence it converges in $H^1(\mathbb{R}^n)$, and its limit must be $u$. Then $u\in H^1(\mathbb{R}^n)=\operatorname{dom}(T)$ and $Tu=\lim_kTu_k=w$ by \eqref{eq:T bounded}.
\end{proof}

We are now in a position to establish that $T$ is an injective bisectorial operator.

\begin{theorem}\label{thm:T is bisectorial}
Let the bounds of the coefficients satisfy
$m_\mathcal{K} > C_S M'_{\mathcal{K}}$
and assume \eqref{eq:derivatives K are Linfinity}. Then
$T$ is an injective bisectorial operator with angle $\omega_\mathcal{K}$ defined in \eqref{eq:definition omega_K}.
\end{theorem}

\begin{proof}
By Lemma~\ref{lem:T closed}, $T$ is closed, and by Remark~\ref{rem:alpha bigger than one}, $\omega_\mathcal{K}\in(0,\frac{\pi}{2})$.

First, we show the inclusion of $\sigma_S(T)$ in the closed double sector of angle $\omega$. Let $s\in\mathbb{R}^{n+1}$ satisfy \eqref{eq:inequality bisector s} and $f\in L^2(\mathbb{R}^n)$. By Theorem~\ref{thm:bisectoriality estimates} and Theorem~\ref{thm:regularity}, there exists
$$u_f\in H^2(\mathbb{R}^n)=\operatorname{dom}(T^2),$$
see Corollary~\ref{cor:domain T2} with $Q_s[T]u_f = f$, and it is unique again by Theorem~\ref{thm:bisectoriality estimates}. Hence $Q_s[T]:\operatorname{dom}(T^2)\to L^2(\mathbb{R}^n)$ is bijective, and its inverse $f\mapsto u_f$ is bounded by \eqref{eq:bound L2 D norms}, that is $s \in \rho_S(T)$. By \eqref{eq:sector identity},
\begin{equation}
\label{eq:T bisectorial 1}
\sigma_S(T) \subseteq \{ s \in \mathbb{R}^{n+1}\,|\, |s| \le \alpha_{\mathcal{K}}|s_0|\}=\overline{D_{\omega_\mathcal{K}}}.
\end{equation}

\medskip

Now we show the estimate for the $S$-resolvent operator. Since
\[S_L^{-1}(s,T)=Q_s[T]^{-1}\overline{s}-TQ_s[T]^{-1},\]
we need a bound of order $|s|^{-2}$ for $Q_s[T]^{-1}$ and of order $|s|^{-1}$ for $TQ_s[T]^{-1}$, uniform outside the larger double sector $D_\varphi$. Fix $\varphi \in (\omega_{\mathcal{K}},\frac{\pi}{2})$ and let $s \in \mathbb{R}^{n+1} \setminus (D_\varphi \cup \{0\})$, then $|s_0|\leq|s|\cos\varphi$, hence
\[
|s|^2-\alpha_\mathcal{K}^2s_0^2\geq|s|^2\big(1-\alpha_\mathcal{K}^2\cos^2\varphi\big)>0,
\]
because $\cos\varphi<\cos\omega_\mathcal{K}=\frac{1}{\alpha_\mathcal{K}}$. For every $f \in L^2(\mathbb{R}^n)$,
let $$u_f:=Q_s[T]^{-1}f$$, then by \eqref{eq:bound L2 D norms},
\begin{equation}
\label{eq:T bisectorial 3}
\|Q_s[T]^{-1}f\|_{L^2} \le \frac{\|f\|_{L^2}}{|s|^2-\alpha_{\mathcal{K}}^2s_0^2} \le \frac{1}{1-\alpha^2_{\mathcal{K}}\cos^2\varphi}\,\frac{\|f\|_{L^2}}{|s|^2},
\end{equation}
and, by \eqref{eq:T bounded} and \eqref{eq:bound L2 D norms},
\begin{equation}
\label{eq:T bisectorial 5}
\|T Q_s[T]^{-1}f\|_{L^2} \le M_{\mathcal{K}}\|u_f\|_D\le \frac{\alpha_{\mathcal{K}}|s|\,\|f\|_{L^2}}{|s|^2-\alpha^2_{\mathcal{K}}s_0^2} \le \frac{\alpha_{\mathcal{K}}}{1-\alpha^2_{\mathcal{K}}\cos^2\varphi}\,\frac{\|f\|_{L^2}}{|s|}.
\end{equation}
Since $\overline{s}$ is a paravector, as a consequence of Lemma~\ref{lem:Clifford norms}(ii) we have $$
\|Q_s[T]^{-1}\overline{s}\|=|s|\,\|Q_s[T]^{-1}\|,
$$ then putting \eqref{eq:T bisectorial 3} and \eqref{eq:T bisectorial 5} together yields
\begin{equation*}
\|S^{-1}_L(s,T)\| \le |s|\,\|Q_s[T]^{-1}\|+\|TQ_s[T]^{-1}\|\le \frac{1+\alpha_{\mathcal{K}}}{1-\alpha^2_{\mathcal{K}}\cos^2\varphi}\,\frac{1}{|s|}.
\end{equation*}
This shows that $T$ is a bisectorial operator of angle $\omega_\mathcal{K}$, with $$C_\varphi=\frac{1+\alpha_\mathcal{K}}{1-\alpha^2_\mathcal{K}\cos^2\varphi}$$ in \eqref{Eq_SL_estimate}.

\medskip

Finally, we show that $T$ is injective. By Lemma~\ref{lem:basic Dirichlet}(iv) with $s=0$, Theorem~\ref{thm:regularity} and Corollary~\ref{cor:domain T2}, for every $u\in\operatorname{dom}(T^2)=H^2(\mathbb{R}^n)$ it holds
\begin{equation}
\label{eq:m-accretive 2}
\operatorname{Sc}\langle T^2u,u\rangle_{L^2}= \operatorname{Sc} q_0^D(u,u) \ge c_\mathcal{K}\|u\|_D^2.
\end{equation}
Let $u \in \ker(T)$, then $Tu=0\in H^1(\mathbb{R}^n)$, so $u\in\operatorname{dom}(T^2)$ and $T^2u = 0$, hence \eqref{eq:m-accretive 2} gives $\|u\|_D=0$, since $c_\mathcal{K}>0$. Then $u$ is constant and belongs to $L^2(\mathbb{R}^n)$, which implies $u=0$.
\end{proof}

Since $T$ is an injective bisectorial operator, the $H^\infty$-functional calculus of \cite{MantovaniSchlosserBisectorial2025} defines $f(T)$ for every intrinsic slice hyperholomorphic function $f$ on a double sector $D_\theta$, $\theta \in (\omega_{\mathcal{K}},\frac{\pi}{2})$, which grows at most polynomially at the origin and at infinity.
This functional calculus is bounded if for every $\theta \in (\omega_{\mathcal{K}},\frac{\pi}{2})$ there exists $c_\theta>0$ such that every bounded intrinsic function $f \in \mathcal{N}^\infty(D_\theta)$ gives a bounded operator $f(T)$ with
$\|f(T)\| \le c_\theta \|f\|_\infty$.
By \cite{ColomboMantovaniSchlosser2026quadratic} this is equivalent to quadratic estimates for $T$, and by \cite[Corollary~3.8]{MantovaniSchlosser2026Projector} it holds for every injective bisectorial operator $T$ whose square $T^2$ is $m$-accretive, that is
\begin{equation*}
\overline{\operatorname{ran}(1+T^2)}=V\quad \text{and}\quad \operatorname{Sc}\langle T^2v,v\rangle\ge 0, \quad v \in \operatorname{dom}(T^2).
\end{equation*}

\begin{proposition}
\label{prop:T2 m accretive}
Let $m_\mathcal{K} > C_S M'_{\mathcal{K}}$ and assume \eqref{eq:derivatives K are Linfinity}. Then $T^2$ is an $m$-accretive operator. In particular, $T$ has a bounded $H^\infty$-functional calculus.
\end{proposition}
\begin{proof}
Let $J \in \mathbb{S}$, since its scalar part is zero we clearly have $J\in\rho_S(T)$ by Theorem~\ref{thm:T is bisectorial}, hence $Q_J[T]=T^2+1$ is bijective and, in particular, $\operatorname{ran}(1+T^2)=V$. Moreover, \eqref{eq:m-accretive 2} gives $\operatorname{Sc}\langle T^2u,u\rangle_{L^2}\ge 0$ for $u \in \operatorname{dom}(T^2)$. Thus $T^2$ is $m$-accretive, and \cite[Corollary~3.8]{MantovaniSchlosser2026Projector} gives the boundedness of the $H^\infty$-functional calculus of $T$.
\end{proof}

The functions $p_\alpha$ and $q_\alpha$ in \eqref{Eq_palpha_qalpha} are connected by
\begin{equation*}
p_\alpha(s) = \operatorname{sgn}(s) q_\alpha(s) \quad \text{and} \quad q_\alpha(s) = \operatorname{sgn}(s) p_\alpha(s),
\end{equation*}
where $\operatorname{sgn}(s)$ denotes the sign of the scalar part of $s$, defined for $\operatorname{Sc}(s)\neq 0$, in particular on $D_\theta$. Indeed, for $\operatorname{Sc}(s)>0$ both functions coincide with $s^\alpha$, while for $\operatorname{Sc}(s)<0$ one has $p_\alpha(s)=-(-s)^\alpha=-q_\alpha(s)$. Since $T$ is injective, $p_\alpha(T)$ and $q_\alpha(T)$ are defined for every $\alpha\in\mathbb{R}$, in particular, using $\operatorname{sgn}=p_0$, we have $\operatorname{sgn}(T)=p_0(T)$, see \cite[Definition~3.12 and Remark~3.2]{ColomboMantovaniSchlosser2026Nonlocalfourierlawsheat}. Since $\operatorname{sgn}$ is a bounded intrinsic function, the operator $\operatorname{sgn}(T)$ is bounded by  Proposition~\ref{prop:T2 m accretive}, and this boundedness is essential for relating the domains of the corresponding fractional powers, as established in the following corollary.

\begin{corollary}\label{cor:domains}
Let $m_\mathcal{K} > C_S M'_{\mathcal{K}}$ and assume \eqref{eq:derivatives K are Linfinity}.
Then for every $\alpha \in \mathbb{R}$
\begin{equation*}
\operatorname{dom} (p_\alpha(T)) = \operatorname{dom} (q_\alpha(T)).
\end{equation*}
\end{corollary}
\begin{proof}
By the product rule of the $H^\infty$-functional calculus \cite[Theorem~5.7]{MantovaniSchlosserBisectorial2025}, that is \[f(T)g(T)\subseteq(fg)(T)\quad\text{with }\operatorname{dom}(f(T)g(T))=\operatorname{dom}((fg)(T))\cap\operatorname{dom}(g(T)),\] applied with $f=\operatorname{sgn}$ and $g=q_\alpha$, we have
\begin{equation*}
\operatorname{dom}\bigl(\operatorname{sgn}(T) q_\alpha(T)\bigr) = \operatorname{dom}(p_\alpha(T)) \cap \operatorname{dom}(q_\alpha(T)) \subseteq \operatorname{dom}(p_\alpha(T)).
\end{equation*}
On the other hand, since $\operatorname{sgn}(T)$ is a bounded operator, $\operatorname{dom}\bigl(\operatorname{sgn}(T) q_\alpha(T)\bigr) = \operatorname{dom}(q_\alpha(T))$. Hence $\operatorname{dom}(q_\alpha(T)) \subseteq \operatorname{dom}(p_\alpha(T))$. Interchanging the roles of $p_\alpha$ and $q_\alpha$ gives the reverse inclusion.
\end{proof}

\subsection{Constant coefficients}

We finally consider a constant matrix $\mathcal{K}$. In this case \eqref{eq:Kij is L-infinity}, \eqref{eq:partial derivatives Kij are L^n}, \eqref{eq:partial derivatives Kij are L^n 2} and \eqref{eq:derivatives K are Linfinity} are trivially satisfied with
\begin{equation*}
M_{\mathcal{K}}=\sum_{i=1}^n \Big( \sum_{m=1}^n |K_{im}|^2 \Big)^{\frac{1}{2}}\quad \text{and}\quad M'_{\mathcal{K}}=0,
\end{equation*}
and \eqref{eq:m_K constant} is equivalent to the invertibility of $\mathcal{K}$. Since $M'_\mathcal{K}=0$, we have $\alpha_\mathcal{K}=\frac{M_\mathcal{K}}{\sqrt{m_\mathcal{K}}}$, and Theorem~\ref{thm:T is bisectorial} reads as follows.
\begin{corollary}\label{cor:constant}
Let $\mathcal{K}$ be an invertible matrix. Then $T$ is an injective bisectorial operator with angle
\begin{equation*}
\omega_{\mathcal{K}}=\arctan\left(\sqrt{\frac{M_\mathcal{K}^2}{m_\mathcal{K}}-1}\right).
\end{equation*}
\end{corollary}

The next result shows that the fractional powers are compatible with the physical interpretation of \eqref{Eq_nonlocal_Fourier}: for a real valued temperature $u$, the function $q_\alpha(T)u$ is again real valued, while $p_\alpha(T)u$ is a vector field and can therefore be interpreted as a heat flux. To prove it, we will use the following notation: we say that an operator $S$ in $L^2(\mathbb{R}^n)$ \emph{acts componentwise} if there exists a linear operator $S_\mathbb{R}$ in the real space $L^2(\mathbb{R}^n;\mathbb{R})$ such that
\[
\operatorname{dom}(S)=\big\{u=\textstyle\sum_{A\in\mathcal{A}}u_Ae_A\;\big|\;u_A\in\operatorname{dom}(S_\mathbb{R})\text{ for all }A\in\mathcal{A}\big\}\quad\text{and}\quad Su=\textstyle\sum_{A\in\mathcal{A}}(S_\mathbb{R}u_A)e_A .
\]
If $S$ acts componentwise, then $S$ maps real-valued functions of $\operatorname{dom}(S)$ to real-valued functions, and $\mathbb{R}^n$-valued functions of $\operatorname{dom}(S)$ to $\mathbb{R}^n$-valued functions, since $(Su)_A=S_\mathbb{R}u_A=0$ whenever $u_A=0$. It is easy to see that real linear combinations, products and inverses of  operators acting componentwise also act componentwise.

\begin{theorem}\label{thm:fractional powers are vector}
Let $\mathcal{K}$ be an invertible matrix. Then for every $\alpha \in \mathbb{R}$ and real-valued $u \in \operatorname{dom}(p_\alpha(T)) = \operatorname{dom}(q_\alpha(T))$:
\begin{enumerate}[label*=\emph{(\roman*)}]
\item $q_\alpha(T)u$ has values in $\mathbb{R}$;
\item $p_\alpha(T)u$ has values in $\mathbb{R}^n$.
\end{enumerate}
\end{theorem}

\begin{proof}
By \eqref{eq:X_im notation}, $X_{im}=0$ for every $i,m \in \{1,\dots,n\}$, hence \eqref{eq:T^2 eq4} gives
\begin{equation}
\label{eq:T^2 costant coefficients}
T^2 = - \sum_{i,l,m=1}^n K_{il}K_{im}\partial_{x_l}\partial_{x_m}.
\end{equation}
Thus $T^2$ is a scalar operator with real coefficients. in particular by Corollary~\ref{cor:domain T2} and \eqref{eq:T^2 costant coefficients}, $T^2$ acts componentwise, with
$$
S_\mathbb{R}=-\sum_{l,m=1}^n(\mathcal{K}^\intercal\mathcal{K})_{lm}\partial_{x_l}\partial_{x_m}$$
 on $H^2(\mathbb{R}^n;\mathbb{R}).$

First, we show that $q_\alpha(T)$ acts componentwise for every $\alpha\in\mathbb{R}$. By Theorem~\ref{thm:T is bisectorial}, $T$ is injective and bisectorial, so \cite[Theorem~3.27]{ColomboMantovaniSchlosser2026Nonlocalfourierlawsheat} gives $q_\alpha(T)=(T^2)^{\frac{\alpha}{2}}$, where the right hand side is the sectorial $H^\infty$-functional calculus of $T^2$ (see \cite[Definition~7.2.5]{ColomboGantner2019}). Now let $k>\frac{|\alpha|}{2}$ and choose the regularizer $e(s)=\frac{s^k}{(1+s)^{2k}}$, we can write
\[(T^2)^{\frac{\alpha}{2}}=(1+T^2)^{2k}(T^2)^{-k}\big(es^{\frac{\alpha}{2}}\big)(T^2),\]
and, exactly as in \cite[Proposition~3.7, Equation (3.18)]{MantovaniSchlosserBisectorial2025}, the bounded operator $(es^{\frac{\alpha}{2}})(T^2)$ has the following integral representation
\[(es^{\frac{\alpha}{2}})(T^2)=\frac{1}{\pi}\int_0^\infty\big(A(r)x(r)-B(r)y(r)\big)\,dr\]
with real-valued functions $x,y$ and
\begin{equation*}
    A(t)=(a(t)-T^2)Q_{a(t)+Jb(t)}[T^2]^{-1}\quad\text{and}\quad B(t)=-b(t)Q_{a(t)+Jb(t)}[T^2]^{-1}
\end{equation*}
where $a$ and $b$ are real-valued functions which appear in the parametrization of the double sector, see also the proof of \cite[Theorem~4.9]{ColomboMantovaniSchlosser2026Nonlocalfourierlawsheat} for an explicit expression of these functions. In particular, the integrand is an  operator acting componentwise for every $r \in (0,\infty)$, hence $q_\alpha(T)$ acts componentwise. Hence if $u\in\operatorname{dom}(q_\alpha(T))$ is real valued, then $q_\alpha(T)u$ is real-valued as well.

\medskip

It remains to show that $p_\alpha(T)u$ has values in $\mathbb{R}^n$ if $u \in \operatorname{dom}(p_\alpha(T))$ is real-valued.
Since $L^2(\mathbb{R}^n)$ is a Hilbert module and $T$ is injective and bisectorial, hence $T$ has dense range (see \cite[Remark~3.24]{ColomboMantovaniSchlosser2026Nonlocalfourierlawsheat}), and the power rule \cite[Theorem~3.23\,i)]{ColomboMantovaniSchlosser2026Nonlocalfourierlawsheat} gives
\begin{equation*}
p_\alpha(T)=\overline{q_{\alpha-1}(T)p_1(T)}=\overline{q_{\alpha-1}(T)T},
\end{equation*}
in particular $q_{\alpha-1}(T)T\subseteq p_\alpha(T)$.

Let $u\in\operatorname{dom}(p_\alpha(T))$ be real-valued, and fix an integer $m\geq|\alpha|+3$. By \cite[Lemma~3.22]{ColomboMantovaniSchlosser2026Nonlocalfourierlawsheat} and its proof, the functions
\[
u_k:=r_k[T]^{\widetilde{m}}u,\qquad r_k[T]:=k^2T^2(T^2+k^2)^{-1}\Big(T^2+\frac{1}{k^2}\Big)^{-1},\quad k\in\mathbb{N},
\]
with an integer $\widetilde{m}\geq\frac{m}{2}$, belong to $\operatorname{dom}(T^m)\cap\operatorname{ran}(T^m)$ and satisfy
\[
u=\lim_{k\to\infty}u_k\qquad\text{and}\qquad p_\alpha(T)u=\lim_{k\to\infty}p_\alpha(T)u_k\qquad\text{in }L^2(\mathbb{R}^n).
\]
Since $r_k[T]$ is a product of operators acting componentwise, each $u_k$ is real valued, and therefore $Tu_k$ is $\mathbb{R}^n$-valued. Moreover
$$Tu_k\in\operatorname{dom}(T^{m-1})\cap\operatorname{ran}(T^{m+1})
\subseteq\operatorname{dom}(T^{m-1})\cap\operatorname{ran}(T^{m-1})
\subseteq\operatorname{dom}(q_{\alpha-1}(T))$$
 by \cite[Lemma~3.22]{ColomboMantovaniSchlosser2026Nonlocalfourierlawsheat}, applied to $q_{\alpha-1}$, which satisfies
 $$
 |q_{\alpha-1}(s)|=|s|^{\alpha-1}\leq\frac{1}{|s|^{j}}+|s|^{j}$$
  for every integer $j\geq|\alpha-1|$. Hence $u_k\in\operatorname{dom}(q_{\alpha-1}(T)T)$ and
\[
p_\alpha(T)u_k=q_{\alpha-1}(T)Tu_k,
\]
which is $\mathbb{R}^n$-valued since $q_{\alpha-1}(T)$ acts componentwise. Since the $\mathbb{R}^n$-valued functions form a closed subspace of $L^2(\mathbb{R}^n)$, the limit $p_\alpha(T)u$ is $\mathbb{R}^n$-valued, which proves (ii).
\end{proof}

\section{Declarations}

{\bf Conflict of Interest}. The author declares that he has no competing interests regarding the publication of this paper.

{\bf Availability of data}. There are no data associated with the research in this paper.

\end{document}